\documentclass[11pt,letterpaper]{amsart}
\usepackage[T1]{fontenc}
\usepackage{lmodern,amsmath,amssymb,amsthm,mathtools,booktabs,array,float,needspace}
\allowdisplaybreaks[1]
\calclayout
\usepackage[expansion=false]{microtype}
\usepackage[hidelinks,hypertexnames=false]{hyperref}
\hypersetup{pdftitle={Fourth-moment asymptotics for Hecke--Maass forms in shrinking cusp strips},pdfauthor={Seokho Jin and Sihun Jo}}
\numberwithin{equation}{section}
\newtheorem{theorem}{Theorem}[section]
\newtheorem{proposition}[theorem]{Proposition}
\newtheorem{lemma}[theorem]{Lemma}
\newtheorem{corollary}[theorem]{Corollary}
\theoremstyle{remark}
\newcommand{\av}{\mathop{\mathrm{av}}\nolimits_{T,G}}
\newcommand{\dd}{\,\mathrm d}
\newcommand{\R}{\mathbb R}\newcommand{\C}{\mathbb C}\newcommand{\Z}{\mathbb Z}
\newcommand{\Var}{\operatorname{Var}}\newcommand{\supp}{\operatorname{supp}}
\makeatletter
\renewcommand{\subsection}{\@startsection{subsection}{2}\z@
  {.7\baselineskip \@plus .2\baselineskip}{.22\baselineskip}{\normalfont\bfseries}}
\makeatother

\title[Fourth moments of Hecke--Maass forms]{Fourth-moment asymptotics for Hecke--Maass forms in shrinking cusp strips}
\date{}
\author{Seokho Jin}
\address{Department of Mathematics, Chung-Ang University, 84 Heukseok-ro,
Dongjak-gu, Seoul 06974, Republic of Korea}
\email{archimed@cau.ac.kr}
\author{Sihun Jo}
\address{Department of Mathematics Education, Woosuk University, 443 Samnye-ro,
Samnye-eup, Wanju-gun, Jeollabuk-do 55338, Republic of Korea}
\email[corresponding author]{sihunjo@woosuk.ac.kr}


\begin{document}
\begin{abstract}
Let $(u_j)$ be a real orthonormal basis of
Hecke--Maass cusp forms of fixed parity on the
modular surface $X$, with Laplace eigenvalues
$1/4+t_j^2$ and hyperbolic area element $\dd A$.
For a cusp strip $S=\{0\le x<1,\ Y\le y<Z\}$
of area $m=Y^{-1}-Z^{-1}$, put
$I_j(S)=\int_S|u_j|^4\dd A$.

We prove unconditionally that for each form,
uniformly for $t_j^{1/2}\le Y<Z\le\infty$,
\[
 I_j(S)=3\int_Y^Z
 \left(\int_0^1|u_j(x+iy)|^2\dd x\right)^2
 \frac{\dd y}{y^2}+O_\epsilon(t_j^{-1+\epsilon}),
\]
without endpoint smoothing.
The error exponent is sharp even for strips of
area $t_j^{-1+\rho}$ for every fixed $0<\rho<1/2$.

In spectral windows $(T,T+G]$, with sums normalized
by $TG$, the mean of
$\sup_{T^{1/2}\le Y<Z\le\infty}
|\sqrt{I_j(S)}-\sqrt{27m/\pi^2}|^2$
is $O_\epsilon(T^{-1+\epsilon})$ for
$1\le G\le T/10$.

On a single set of natural density one in each
parity, for every fixed $0<\rho<1/2$,
$I_j(S)/m=27/\pi^2+O(t_j^{-\rho/2+o(1)})$
uniformly for $t_j^{1/2}\le Y<Z\le\infty$ and
$m\ge t_j^{-1+\rho}$.
The uniform relative asymptotic fails at area
$t_j^{-1}$: the strip $t_j/2\le y<t_j$ has
exponentially small fourth moment.

For $T^{1/2+\eta}\le G\le T/10$, $0<\eta<1/2$,
the mean absolute global fourth-moment error
from $9/\pi$ is
$O_{\eta,\epsilon}(T^{-\min(\eta,1/12)+\epsilon})$.
On the same density-one set,
$\int_X|u_j|^4\dd A=9/\pi+O(t_j^{-1/12+o(1)})$.
\end{abstract}
\maketitle
\setlength{\abovedisplayskip}{4.2pt plus 4pt minus 2.1pt}
\setlength{\belowdisplayskip}{4.2pt plus 4pt minus 2.1pt}
\setlength{\belowdisplayshortskip}{2pt plus 4pt minus 1pt}

\section{Introduction}
Let $X=\Gamma\backslash\mathbb H$, where $\Gamma=\mathrm{SL}_2(\Z)$,
$\dd A=\dd x\,\dd y/y^2$, and $v_X=\operatorname{vol}(X)=\pi/3$.
Fix one parity under $z\mapsto-\bar z$, and let $(u_j)$ be a real
orthonormal Hecke basis of the corresponding cuspidal subspace of
$L^2(X,\dd A)$, with Laplace eigenvalues $1/4+t_j^2$.
Arithmetic quantum unique ergodicity (QUE) \cite{Lin,Sound} gives
$|u_j|^2\dd A\to\dd A/v_X$ weakly as $t_j\to\infty$.
Berry's random wave model \cite{Berry,HR,HKD} predicts that the values of $u_j$, sampled with respect to
$\dd A/v_X$, tend in distribution to a centered Gaussian of
variance $1/v_X$. Its fourth moment is
$c_4=3/v_X^2=27/\pi^2$, although convergence in distribution alone
does not imply convergence of fourth moments.
For a fixed region $S$ of positive hyperbolic area with boundary
of area zero, this predicts
$\int_S|u_j|^4\dd A=c_4|S|+o(1)$, where $|S|$ denotes hyperbolic
area. For compact $S$ this is the fourth-moment case of
\cite[Conjecture~1.1]{HumShr}.

Buttcane and Khan \cite[Theorem~1.1]{BK} proved the global
fourth-moment asymptotic with a power saving for individual
level-one forms under the generalized Lindel\"of hypothesis (GLH). Humphries and Khan
\cite[Theorem~1.9]{HKD} obtained an unconditional power saving for
dihedral newforms of fixed squarefree level $D>1$, $D\equiv1\pmod4$,
and quadratic character $\left(\frac{D}{\cdot}\right)$.
At level one, Ki \cite[Theorem~1.1 and Remark~1.2]{Ki} proved
$\int_X|u_j|^4\dd A\ll_\epsilon t_j^\epsilon$ unconditionally.
Zhu \cite[Theorem~1.1]{Zhu} proves that $|u_j|^4\dd A$ converges
weakly to $c_4\dd A$ against bounded continuous test functions.
In particular,
\[
 e_j:=\left|\int_X|u_j|^4\dd A-\frac9\pi\right|=o(1).
\]

For $1\le Y<Z\le\infty$, let $A(Y,Z)$ be the image in $X$ of
$\{0\le x<1,\ Y\le y<Z\}$, of area $m(Y,Z)=Y^{-1}-Z^{-1}$,
where $1/\infty=0$. Write
\[
 I_j(Y,Z)=\int_{A(Y,Z)}|u_j|^4\dd A,\qquad
 M_j(Y)=I_j(Y,\infty),\quad M_j(\infty)=0.
\]
Zhu's theorem gives $M_j(Y)\to c_4/Y$ for fixed $Y$, since cusp
boundaries have area zero. Since each $M_j(Y)$ is nonincreasing in $Y$ and the limit is
continuous on $[1,\infty]$, the convergence is uniform. Thus $I_j(Y,Z)=M_j(Y)-M_j(Z)=c_4m(Y,Z)+o(1)$ uniformly
in both endpoints.
The error need not be $o(m(Y,Z))$ when the area tends to zero.

The turning heights of the positive Fourier modes are $t_j/(2\pi n)$.
Their reciprocals are equally spaced, so a strip of area $m(Y,Z)$
contains $t_jm(Y,Z)/(2\pi)+O(1)$ turning heights. The natural
area scale is therefore $t_j^{-1}$.

We define natural density separately in each parity by counting forms with $t_j\le R$, with
multiplicity, as $R\to\infty$.
We prove uniform relative estimates on
a common density-one set for $Y\ge t_j^{1/2}$ and
$m(Y,Z)\ge t_j^{-1+\rho}$, for each fixed $0<\rho<1/2$.
The strip $t_j/2\le y<t_j$ has area $t_j^{-1}$ but exponentially
small fourth moment (Section~7.4), so this uniform relative
asymptotic cannot hold at area $t_j^{-1}$ over the full height range.
We also obtain power-saving estimates for the global fourth moment
and varying cusp tails. The strip estimates require no endpoint
smoothing, and our quantitative results do not use Zhu's theorem.

\subsection{Fourth moments in shrinking cusp strips}

Put
\[
 V_j(y)=\int_0^1|u_j(x+iy)|^2\dd x,\qquad
 U_j(y)=\int_0^1|u_j(x+iy)|^4\dd x.
\]
For $y\ge1$ these are the second and fourth moments on a closed
horocycle with normalized arclength. For a fixed horocycle,
Sarnak \cite[point~4]{SarnakReznikov} conjectured Gaussian moments
and Young \cite[Conjecture~1.4 in the 2013 preprint]{YoungThin}
formulated a weighted second-moment conjecture.
For holomorphic Hecke eigenforms, Nordentoft, Petridis and Risager
\cite[Theorem~1.2 and Proposition~1.1]{NPR} proved power-saving
variance bounds for mass integrated against smooth test functions at growing heights,
averaging over forms and weights, and exhibited failure of
equidistribution at smaller scales.

On each strip we estimate the integral of $U_j(y)-3V_j(y)^2$
against $\dd y/y^2$. Here $3V_j(y)^2$ is the fourth moment of
a centered Gaussian with variance $V_j(y)$. In Section~5 we prove estimates for the spectral
mean of the integral of $|V_j-1/v_X|^2$ over height intervals. Throughout,
$\epsilon>0$ is arbitrary.
\begin{theorem}[Individual strip estimate]\label{prop:strip}
For either parity, $T<t_j\le11T/10$, and $T^{1/2}\le Y<Z\le\infty$,
we have
\begin{equation}\label{eq:stripdet}
 \left|I_j(Y,Z)-3\int_Y^Z V_j(y)^2\frac{\dd y}{y^2}\right|
 \ll_\epsilon T^{-1+\epsilon},
\end{equation}
uniformly in the form and both endpoints.
Moreover, for every fixed $0<\rho<1/2$ and $\epsilon>0$, for all
sufficiently large $t_j$ there is a strip of area $t_j^{-1+\rho}$,
with $Y\ge t_j^{1/2}$, on which
\[
 \left|I_j(Y,Z)-3\int_Y^Z V_j(y)^2\frac{\dd y}{y^2}\right|
 \gg_{\rho,\epsilon}t_j^{-1-\epsilon}.
\]
\end{theorem}

The proof uses the Fourier pairing identity \eqref{eq:pair}:
the difference $U_j-3V_j^2$ consists of unpaired Fourier terms
(tuples of four nonzero indices with sum zero and no opposite
pair) and a nonpositive correction for overlaps of the three
pairings.
The upper bound in \eqref{eq:stripdet} holds for the real
Fourier--Bessel expansions of Lemma~\ref{lem:fbstrip} with
coefficients $a_n$ of polynomial growth satisfying
$\sum_{1\le n\le L}|a_n|^4\ll_\epsilon t^\epsilon L$ for
$1\le L\le2t$ and every $\epsilon>0$, where $t$ is the spectral
parameter. No Hecke relations are needed; see also
\cite[\S2]{NelsonKi}.

The fixed lower cutoff on $n/t_j$ in Zhu's approximation
\cite[\S10.1]{Zhu} cannot be retained at growing heights, since the indices in the
oscillatory range satisfy $|n|/t_j<1/(2\pi y)$.
For $y\ge T^{1/2}$, the spacing $2\pi y/t_j\gg t_j^{-1/2}$
of distinct scaled Bessel arguments exceeds the transition width
$t_j^{-2/3}$. If $x_1>x_2$ are the two largest scaled absolute
arguments of an unpaired tuple, the other three factors remain
oscillatory where $|1-x_1^2|\le(x_1-x_2)/100$. We use the differential equation for the
factor with the largest index, without replacing that factor by an asymptotic approximation.
Away from this interval we use phase-derivative estimates and
exponential decay. The resulting bound \eqref{eq:unpairedtotal},
including the endpoint terms, is
$O_\epsilon(t_j^\epsilon(Y^{-2}+t_j^{-7/12}Y^{-5/4}))$
for $T^{1/2}\le Y\le T$. In this argument, the restriction $Y\ge T^{1/2}$ in
\eqref{eq:stripdet} comes from the term $Y^{-2}$. This argument neither
determines its optimal lower height nor applies to arbitrary integrals of products of four
Bessel functions of the type in \cite[\S15]{NelsonKi}.

For sharpness take $Y=t_j/(t_j^\rho+4)$ and $Z=t_j/4$,
so the strip has area $t_j^{-1+\rho}$.
The first Fourier mode alone gives a contribution
$\gg_{\rho,\epsilon}t_j^{-1-\epsilon}$ to the magnitude of the
overlap correction, while the contribution of the unpaired terms is smaller than $t_j^{-1}$
by a power of $t_j$. This proves sharpness of \eqref{eq:stripdet},
not optimality of the relative error with main term $c_4m(Y,Z)$.

For large $T$ and $1\le G\le T$, define
\[
 \av a_j=\frac1{TG}\sum_{T<t_j\le T+G}a_j,
\]
where forms of the chosen parity are counted with multiplicity.
By \eqref{eq:counting}, $\av1\asymp1$ for $G\ge(\log T)^2$
and $\av1\ll_\epsilon T^\epsilon$ for $1\le G\le T$.
For $1\le G\le T/10$ and $T^{1/2}\le Y<Z\le\infty$,
\eqref{eq:stripdet} and the reverse triangle inequality in
Section~5.3 give
\[
 \begin{aligned}
 &|\sqrt{I_j(Y,Z)}-\sqrt{c_4m(Y,Z)}|^2\\
 &\quad\ll_\epsilon T^{-1+\epsilon}
 +\int_{T^{1/2}}^\infty |V_j(y)-1/v_X|^2\frac{\dd y}{y^2}.
 \end{aligned}
\]
The right-hand side is independent of both endpoints and has spectral
mean $O_\epsilon(T^{-1+\epsilon})$ by \eqref{eq:stripvar} and
\eqref{eq:counting}.
\begin{theorem}[Moving endpoints]\label{th:strip}
For either parity and every $1\le G\le T/10$,
\begin{equation}\label{eq:stripmax}
 \av\sup_{T^{1/2}\le Y<Z\le\infty}
 \left|\sqrt{I_j(Y,Z)}-\sqrt{c_4m(Y,Z)}\right|^2
 \ll_\epsilon T^{-1+\epsilon}.
\end{equation}
\end{theorem}

\begin{corollary}[Shrinking strips]\label{cor:strip}
Fix $0<\rho<1/2$ and $a>0$. For $1\le G\le T/10$, take the supremum over $T^{1/2}\le Y<Z\le\infty$ with $m(Y,Z)\ge aT^{-1+\rho}$. Then
\[
 \av\sup_{Y,Z}\left|\frac{I_j(Y,Z)}{c_4m(Y,Z)}-1\right|
 \ll_{a,\epsilon}T^{-\rho/2+\epsilon}.
\]
For $0<\beta<\rho/2$, at most $O_{a,\epsilon}(TG\,T^{-\rho+2\beta+\epsilon})$ forms in the window have relative error exceeding $T^{-\beta}$ on at least one such strip. For $G\ge(\log T)^2$ this is a proportion $O_{a,\epsilon}(T^{-\rho+2\beta+\epsilon})$.
\end{corollary}

The strip with exponentially small fourth moment also gives a lower bound
$\gg T^{-1}$ for the left-hand side of \eqref{eq:stripmax} when
$G=T/10$, by \eqref{eq:counting}. The critical area for strips with
$Z=o(t_j)$ and the optimal exponent in Corollary~\ref{cor:strip}
are not determined here.

\subsection{The global fourth moment and cusp tails}
At lower heights, individual unpaired terms need not oscillate
appreciably. For example, the tuple $(n+1,n-1,-n,-n)$, $n\ge2$,
with Bessel signs $(+,+,-,-)$ has phase variation $O(B^2/t_j)$
on $[B,2B]$ when the scaled arguments stay in a fixed compact
subinterval of $(0,1)$ (see \eqref{bs:rectangle}); this is $o(1)$
for $B=o(t_j^{1/2})$. We treat such terms by spectral averaging
of shifted convolution sums of Hecke eigenvalues. For related
phase identities see \cite{Ki,AdveHammonds,NelsonKi}
and \cite[\S1.4]{Zhu}. This gives a power saving for the mean absolute error in the global
fourth-moment asymptotic.
\Needspace{8\baselineskip}
\begin{theorem}[Global fourth moment in spectral windows]\label{th:main}
Let $0<\eta<1/2$ and $\tau_*=\min(\eta,1/12)$. For every $\epsilon>0$,
uniformly for $T^{1/2+\eta}\le G\le T/10$, we have
\begin{equation}\label{eq:main}
  \frac1{TG}\sum_{T<t_j\le T+G}e_j
    \ll_{\eta,\epsilon} T^{-\tau_*+\epsilon}.
\end{equation}
\end{theorem}

For fixed $0<\delta<1/12$, Corollary~\ref{cor:density} bounds the
number of forms in each parity with $2\le t_j\le R$ and
$e_j>t_j^{-\delta}$ by $O_{\delta,\epsilon}(R^{2-1/12+\delta+\epsilon})$.
For cusp tails, we also obtain a relative estimate over a wider
range of heights, in every window with $1\le G\le T/10$.
\begin{theorem}[The fourth moment for varying cusp regions]\label{th:cusp}
For either parity, $1\le G\le T/10$ and $2\le L\le U\le T$, we have
\begin{equation}\label{eq:hybrid}
 \av\sup_{L\le Y\le U}\left|YM_j(Y)/c_4-1\right|
 \ll_\epsilon T^\epsilon
 \left(L^{-1/2}+(U/T)^{1/4}\right).
\end{equation}
\end{theorem}

Theorem~\ref{th:cusp} gives a power-saving estimate for $L=T^b$, $U=T^h$ with
$0<b\le h<1$, but not for bounded $L$. In fact, in Section~7.2 we prove a stronger estimate
without smoothing. Put $F_j(Y)=|YM_j(Y)/c_4-1|$ and $d_T(Y)=Y^{-1/2}+(Y/T)^{1/4}$. Then
\begin{equation}\label{eq:max}
 \av\left(\sup_{2\le Y\le T}\frac{F_j(Y)}{d_T(Y)}\right)^2\ll_\epsilon T^\epsilon .
\end{equation}
The tail bound alone does not recover Corollary~\ref{cor:strip}:
if $Y=T^{1/2}$ and $m(Y,Z)=T^{-1+\rho}$, $0<\rho<1/2$, then
$Z\sim Y$, and
\eqref{eq:hybrid} bounds each absolute tail error in mean by
$O_\epsilon(T^{-5/8+\epsilon})$. Subtraction gives only
$O_\epsilon(T^{3/8-\rho+\epsilon})$ for the relative strip error,
with no saving for $\rho\le3/8$.

In the longer windows of Theorem~\ref{th:main}, smoothing the lower
boundary gives a power saving even at bounded heights (Section~7.3).
Together with Theorems~\ref{th:strip} and~\ref{th:main}, it yields
the following simultaneous estimates.
\Needspace{9\baselineskip}
\begin{corollary}[A common density-one set]\label{th:allcusp}
Under the hypotheses of Theorem~\ref{th:main}, put $\kappa=\min(2\eta/3,1/12)$. For $2\le U\le T$,
\[
 \av\sup_{2\le Y\le U}|YM_j(Y)/c_4-1|
 \ll_{\eta,\epsilon}T^\epsilon
       \left(T^{-\kappa}+(U/T)^{1/4}\right).
\]
Moreover, in each parity there is a single
set $\mathcal S$ of natural density one on
which, as $t_j\to\infty$,
\[
 \begin{aligned}
 e_j &\le t_j^{-1/12+o(1)},\\
 \sup_{t_j^{1/2}\le Y<Z\le\infty}
       |\sqrt{I_j(Y,Z)}-\sqrt{c_4m(Y,Z)}|&\le t_j^{-1/2+o(1)},\\
 \sup_{2\le Y\le t_j}
 \frac{|YM_j(Y)/c_4-1|}{t_j^{-1/12}+(Y/t_j)^{1/4}}
 &\le t_j^{o(1)}.
 \end{aligned}
\]
In particular, on this same set, for every fixed $0<\rho<1/2$ and $0<h<1$,
\begin{equation}\tag{1.5a}\label{eq:common}
 \begin{aligned}
 \sup_{\substack{t_j^{1/2}\le Y<Z\le\infty\\m(Y,Z)\ge t_j^{-1+\rho}}}
 \left|\frac{I_j(Y,Z)}{c_4m(Y,Z)}-1\right|
 &\le t_j^{-\rho/2+o(1)},\\
 \sup_{2\le Y\le t_j^h}|YM_j(Y)/c_4-1|
 &\le t_j^{-\min\{1/12,(1-h)/4\}+o(1)}.
 \end{aligned}
\end{equation}
\end{corollary}

Section~7.4 also gives $F_j(t_j)\to1$ along the entire spectrum,
so the relative cusp-tail asymptotic fails at $Y=t_j$.

\subsection{Geometric consequences}

Let $K_j(y)$ count the distinct sign-changing zeros of
$x\mapsto u_j(x+iy)$ on $\R/\Z$, and put $K_j(y)=0$ if this
restriction vanishes identically. The horocycle has hyperbolic
length $1/y$, or $t_j/y$ in units of $t_j^{-1}$.
For even forms, Ghosh, Reznikov and Sarnak \cite[Theorems~1.4 and~5.6]{GRS}
studied zeros at fixed and selected moving heights; their
moving-height lower bounds in \cite[Theorem~A.7]{GRS} use a
quantitative QUE hypothesis. Ki \cite[Theorem~1.4(1)]{Ki} proved
that for each even form most pieces of length $t_j^{-1+\epsilon}$
in a partition of a fixed unit height interval contain a
horocycle with $\gg_{\epsilon_1}t_j^{1-\epsilon_1}$ zeros, for
$0<\epsilon_1<\epsilon/10^7$.
\Needspace{7\baselineskip}
\begin{corollary}[Sign changes on horocycles]\label{cor:sign}
Fix $0<\rho<1/2$, $\delta>0$. On $\mathcal S$ chosen in the proof of Corollary~\ref{th:allcusp}, for all $t_j^{1/2}\le Y<Z\le\infty$ with $m=m(Y,Z)\ge t_j^{-1+\rho}$,
\[
 \frac1m\int_Y^Z\mathbf1_{\{K_j(y)<t_j^{1-\delta}/y\}}\frac{\dd y}{y^2}
 \le t_j^{-\min\{\rho,\delta\}+o(1)} .
\]
\end{corollary}

The estimate holds for both parities on their respective
density-one sets.
In particular, for each fixed $0<\sigma<\rho$, outside a set
of relative $\dd y/y^2$-measure $O(t_j^{-\sigma/2+o(1)})$
in each such strip, we have $K_j(y)\ge t_j^{\rho-\sigma}$
(Section~8.1).

Corollary~\ref{cor:balls} gives a quantitative variance estimate
for ball averages below the wavelength scale. Humphries
\cite[Proposition~5.1]{HumShr} obtained the limit $6/\pi$ under
GLH for $R\asymp t_j^{-\delta}$, $\delta>1$. Zhu's theorem
\cite[Theorem~1.1]{Zhu} and
the individual bound in Section~8.2 give this limit unconditionally
for $R=o(t_j^{-1})$. Our estimate gives a rate of convergence in spectral mean.

\subsection{Outline of the proofs}\label{sec:proof-outline}

Sections~\ref{bs:section} and~\ref{sec:strips} prove the individual
strip estimate using the decomposition by distance from a turning
point in \cite[\S3]{Ki}. Lemma~\ref{lem:positive-unfold} extends
\cite[Theorem~5.6]{NelsonEval} to $L^1(X)$ and gives
\[
 \int_X f\dd A=\int_0^\infty\left(\int_0^1 f(x+iy)\dd x\right)\dd\omega,
 \qquad \dd\omega=w(y)\frac{\dd y}{y^2},
\]
where $0<w(y)<1$. For $f=1$ and $f=|u_j|^2$, the unfolding identity gives
$\int\dd\omega=v_X$ and $\int V_j\dd\omega=1$.
Substituting $f=|u_j|^4$ and completing the square, we obtain
\begin{equation}\label{eq:split}
 \int_X |u_j|^4\dd A-\frac9\pi
 =\int_0^\infty (U_j-3V_j^2)\dd\omega
 +3\int_0^\infty (V_j-3/\pi)^2\dd\omega .
\end{equation}
Section~5 bounds the spectral mean of the second integral by
$O_\epsilon(T^\epsilon(T^{-2/3}+1/(\sqrt T\,G)))$.
The proof first approximates $V_j$ by a constant independent of
the height. Let $\lambda_j(n)$ denote the Hecke eigenvalues. The identity
$\lambda_j(n)^2=\sum_{\ell\mid n}\lambda_j(\ell^2)$
reduces the nonoscillatory part to sums over square indices,
which are estimated by an integrated Riemann-sum bound and
Young's large sieve \cite[Theorem~1.2]{Young}.
We use \eqref{eq:projection}, which follows from $\int V_j\dd\omega=1$, to normalize the
constant without evaluating its Hecke sum.

For the first integral, Section~\ref{sec:cusp} uses the
Fourier--Bessel cutoff of Section~\ref{bs:section} and estimates
the remaining unpaired terms by Proposition~\ref{prop:scale}.
Zhu \cite[Theorem~1.2 and \S7]{Zhu} obtains a logarithmic saving
by averaging over large shifts and uses QUE for fixed shifts.
Here we average over forms; see \cite[Theorem~1.7]{Jung}.
The change of variables $y=Y(t_j/T)z$ in Section~6 makes
$2\pi ny/t_j=2\pi nYz/T$ independent of $j$. For the terms treated
by spectral averaging, write the signed indices as
$(u+h,v,-v-h,-u)$ with $h\ne0$. Using Fourier inversion for the restriction on $u-v$, we
bound the contribution of these terms by weighted
sums of absolute squares of
$\sum_n b_n\lambda_j(n)\lambda_j(n+h)e^{it_j\Omega_n}$.
The coefficients
$b_n$, their support and the frequencies $\Omega_n$ are independent
of $j$ for fixed rescaled height, shift, Fourier mode and block.
We keep the Fourier normalization factor, which depends on $j$, outside the shifted sum and
bound the rescaled test function before taking the spectral average. By the Hecke relation, each shifted sum can be written as a linear combination of
Hecke eigenvalues. The $\ell^2$ norm of the new coefficient vector is at most that of the
original vector times the number of positive divisors of $|h|$ (Lemma~\ref{lem:fixed}).
Let $\Delta$ denote the frequency spread. In Section~6.2 we obtain
$G^{-1}+\Delta\ll T^{-1/8}$ on each nonempty block in the
windows of Theorem~\ref{th:main}, so $G^{-1}+\Delta<1$
for sufficiently large $T$.
In the proof of Lemma~\ref{lem:fixed}, we remove a common phase and partition the spectral
window into intervals of length
$D\ge1$ with $D\Delta\le1$. By \eqref{eq:fixed-phase}, the large
sieve applies to coefficient vectors independent of $j$, and
the derivative term is bounded by the same expression as the endpoint term, multiplied by
$D^2\Delta^2\le1$.
See also \cite[\S5, Lemma~5.1]{SZ}.
The other terms are bounded by integration by parts.
The two terms determining the final error bound are $T^{-\eta}$ from spectral averaging and
$T^{-1/12}$ from the $L^4$ approximation, up to arbitrarily small
powers of $T$; see \eqref{eq:costs}.

\paragraph*{AI methodology.}
OpenAI's ChatGPT \cite{ChatGPTTool} was used to assist with developing and
checking proofs, exploring alternative arguments and possible
counterexamples, searching the literature, and running numerical tests.
The numerical tests were used for exploration and to check calculations;
the proofs do not rely on them.

\section{Preliminaries}\label{sec:height}
Unless indicated otherwise, $T$ is large, $1\le G\le T/10$,
and $j$ ranges over the forms of the chosen parity with
$T<t_j\le T+G$.
Put $t=t_j$, $c_X=1/v_X$, $y_0=(8\log T)^{-1}$, and let
$\lambda$ be the measure on $(0,\infty)$ given by $\dd\lambda=\dd y/y^2$. We write $A\ll_* B$ or $A=O_*(B)$ if $|A|\ll_\delta T^\delta B$ for every $\delta>0$. Constants may depend on fixed parameters and fixed smooth functions. Bounds involving suprema are uniform over the indicated classes.

For a function $f$ put
\[
 V(f;y)=\int_0^1|f(x+iy)|^2\dd x,\qquad
 U(f;y)=\int_0^1|f(x+iy)|^4\dd x.
\]
We write $V_j(y)=V(u_j;y)$ and $U_j(y)=U(u_j;y)$.

\subsection{The first Fourier coefficient}
Write $e(x)=e^{2\pi i x}$ and
\[
 u_j(x+iy)=\sqrt y\sum_{n\ne0}\rho_j(n)K_{it}(2\pi|n|y)e(nx),
\]
where $K_\nu$ denotes the modified Bessel function
of the second kind.
For the normalized Hecke operator
\[
 (T_m f)(z)=m^{-1/2}\sum_{ad=m}\sum_{b\bmod d}f((az+b)/d),
\]
write $T_m u_j=\lambda_j(m)u_j$, with $\lambda_j(m)\in\mathbb R$. Comparing positive Fourier
coefficients, we obtain
\[
 \lambda_j(m)\rho_j(n)=\sum_{a\mid(m,n)}\rho_j(mn/a^2),\qquad \lambda_j(1)=1.
\]
For $n=1$, this gives $\rho_j(m)=\rho_j(1)\lambda_j(m)$ with $\rho_j(1)\ne0$ by reality and $\|u_j\|_2=1$, and hence the Hecke relation for $\lambda_j$. Write $\ell=0,1$ for even and odd forms. Since $\overline{\rho_j(n)}=\rho_j(-n)=(-1)^\ell\rho_j(n)$, choose the sign so $\rho_j(1)=i^\ell|\rho_j(1)|$. With $s_j=|\rho_j(1)|^2e^{-\pi t}$ we have
\begin{equation}\label{eq:fourier}
 \begin{gathered}
 u_j(x+iy)=s_j^{1/2}\sqrt y\sum_{n\ne0}
       (i\operatorname{sgn}n)^\ell\lambda_j(|n|) B_{t_j}(2\pi |n|y)e(nx),\\
 B_t(v)=e^{\pi t/2}K_{it}(v).
 \end{gathered}
\end{equation}
Write $L_j=L(1,\operatorname{sym}^2u_j)$, where
$L(s,\operatorname{sym}^2u_j)$ is the symmetric-square
$L$-function without the archimedean factor. We use
\begin{equation}\label{eq:weights}
 s_j=(1+e^{-2\pi t_j})/L_j,\qquad
 L_j^{\pm1}\ll_\epsilon T^\epsilon,\qquad
 s_j^2\ll_\epsilon T^\epsilon L_j^{-1}.
\end{equation}

To verify the normalization, let $\Gamma_\infty$ be the stabilizer
of infinity including $-I$, and put
\[
 E(z,s)=\sum_{\gamma\in\Gamma_\infty\backslash\Gamma}(\Im\gamma z)^s,\quad
 Q_z(c,d)=|cz+d|^2/y,\quad
 \Theta_z(v)=\sum_{(c,d)\in\Z^2}e^{-\pi vQ_z(c,d)}.
\]
Poisson summation gives $\Theta_z(v)=v^{-1}\Theta_z(1/v)$
(the dual form is $Q_z(-d,c)$). Group the rows by their common divisor; there are two
primitive rows, differing by sign, for each coset. Splitting the Mellin integral at $1$, we
obtain, for real $s>1$,
\begin{equation}\tag{2.2a}\label{eq:theta-res}
\begin{aligned}
 2\pi^{-s}\Gamma(s)\zeta(2s)E(z,s)
 &=\frac1{s-1}-\frac1s\\
 &\quad+\int_1^\infty(\Theta_z(v)-1)(v^s+v^{1-s})\frac{\dd v}{v}.
\end{aligned}
\end{equation}
On the standard fundamental domain $Q_z(c,d)\ge1/y$ for
nonzero rows and $\Theta_z(v)-1\ll(1+\sqrt y)e^{-\pi v/(2y)}$
for $v\ge1$. The integral is therefore
$O((1+\sqrt y)(1+y^{3/2}))$ for $1<s\le3/2$; cuspidal decay
and \eqref{eq:theta-res} give
\[
 \lim_{s\to1^+}(s-1)\int_X|u_j|^2 E(z,s)\dd A
 =\frac{\pi}{2\zeta(2)}=\frac3\pi.
\]
Put $I_t(s)=\int_0^\infty K_{it}(v)^2v^{s-1}\dd v$.
Unfolding and Parseval give
\[
 \begin{aligned}
 \int_X|u_j|^2E(z,s)\dd A
 &=\frac{2|\rho_j(1)|^2}{(2\pi)^s}I_t(s)
   \sum_{n\ge1}\frac{\lambda_j(n)^2}{n^s}\\
 &=\frac{2|\rho_j(1)|^2}{(2\pi)^s}I_t(s)
   \frac{\zeta(s)L(s,\operatorname{sym}^2u_j)}{\zeta(2s)}.
 \end{aligned}
\]
The first series converges for $s>1$ by unfolding. The identity
$\lambda_j(n)^2=\sum_{d\mid n}\lambda_j(d^2)$ gives, by M\"obius
inversion, absolute convergence of $\sum_d\lambda_j(d^2)d^{-s}$.
The second equality follows from the local Hecke generating series
$\sum_{r\ge0}\lambda_j(p^{2r})p^{-rs}=(1-p^{-2s})L_p(s,\operatorname{sym}^2u_j)$.
Mellin inversion of \cite[10.32.19]{DLMF}, with orders $it,-it$
and variable $s/2$, gives for real $s>0$
\begin{equation}\tag{2.2b}\label{eq:k-mellin}
 I_t(s)=
 \frac{2^{s-3}\Gamma(s/2)^2|\Gamma(s/2+it)|^2}{\Gamma(s)} .
\end{equation}
By \cite[5.4.4]{DLMF}, $I_t(1)=\pi^2/(4\cosh\pi t)$.
Taking residues, we obtain
\begin{equation}\tag{2.2c}\label{eq:rho-res}
 \frac3\pi=\frac{|\rho_j(1)|^2}{\pi}\frac{\pi^2}{4\cosh\pi t}
             \frac{L_j}{\zeta(2)},\qquad
 |\rho_j(1)|^2=\frac{2\cosh\pi t}{L_j}.
\end{equation}
By \cite[(13)--(14)]{GRS},
$s_j^{\pm1}\ll_\epsilon T^\epsilon$ in either parity; see also
\cite[Theorem~0.2 and Corollary~0.3]{HL}.
Since $s_j^2L_j=(1+e^{-2\pi t})s_j$, this proves \eqref{eq:weights}.
No effective implied constant is needed.

\subsection{Hecke eigenvalues and the spectral large sieve}
Ghosh, Reznikov and Sarnak \cite[\S3.2, Lemma~3.6]{GRS} give,
for either parity,
\begin{equation}\label{eq:grs}
 \sum_{1\le n\le N}|\lambda_j(n)|^4\ll_\epsilon N(t_jN)^\epsilon
 \qquad(1\le N\ll T\log T).
\end{equation}
With $d(n)$ the divisor function, local unitarity and the Hecke
recurrence also give $|\lambda_j(n)|\le d(n)\sqrt n\le2n$.
For $Q\ge1$, $1\le G\le T$ and coefficients independent of $j$,
\begin{equation}\label{eq:sieve}
 \sum_{T<t_j\le T+G}L_j^{-1}\left|\sum_{q\le Q}c_q\lambda_j(q)\right|^2
 \ll_\epsilon (TQ)^\epsilon (TG+Q)\sum_{q\le Q}|c_q|^2 .
\end{equation}
This is \cite[(1.3)]{Young} on dyadic blocks, with the logarithmic
Cauchy--Schwarz loss absorbed in $\epsilon$. By Section~2.1, the harmonic weight is
$L_j^{-1}$; by positivity, we may restrict the sum to either parity.

For $1\le D\le B$, $I=(B,B+D]\subset(T,T+G]$ and
$Q\ll(T\log T)^2$, \eqref{eq:sieve} and $s_j^2L_j\ll_*1$ give
\begin{equation}\tag{2.4a}\label{eq:local-sieve}
 \sum_{t_j\in I}s_j^2\left|\sum_{q\le Q}a_q\lambda_j(q)\right|^2
 \ll_* (TD+Q)\sum_{q\le Q}|a_q|^2 .
\end{equation}
Both $I$ and the coefficient vector, including its support,
are independent of $j$. For square indices see \eqref{hv:vector}.

Let $N_\pm(R)$ count even and odd forms, respectively, with
$0<t_j\le R$, including multiplicity. By
\cite[Appendix~A, Lemma~A.1]{SZ} (taking the right limit),
\begin{equation}\tag{2.4b}\label{eq:counting}
 N_\pm(R)=\frac{R^2}{24}+O(R\log(2R)),\quad
 \av1=\frac{2+G/T}{24}+O\left(\frac{\log(2T)}G\right).
\end{equation}
Thus $\av1\asymp1$ for $G\ge(\log T)^2$ and large $T$,
and $\av1\ll1+\log(2T)/G\ll_*1$ for all $G\ge1$.

\subsection{Unfolding over a full period}
The weight below corresponds at level one to the choice $H(s)=s$ in
\cite[Theorem~5.6]{NelsonEval}. Since that theorem assumes decay at the cusps,
we prove the unfolding formula directly for $L^1(X)$, including the constant function.

Put $w(y)=2\sum_{m\ge1}(2\pi m^2/y-1)e^{-\pi m^2/y}$ and
$\dd\omega=w(y)\dd y/y^2$.
For $f\in L^1(X)$, we use $f$ also for its
$\Gamma$-invariant lift to $\mathbb H$.
\begin{lemma}[Unfolding with a positive weight]\label{lem:positive-unfold}
For $f\in L^1(X)$ one has
\begin{equation}\label{eq:unfold}
 \begin{gathered}
 \int_X f\dd A=\int_0^\infty\left(\int_0^1 f(x+iy)\dd x\right)\dd\omega,\\
 0<w(y)<1,\qquad \int_0^\infty\dd\omega=v_X .
 \end{gathered}
\end{equation}
\end{lemma}
\begin{proof}
Differentiating the Poisson identity of Section~2.1 in the form
$v^{1/2}\Theta_z(v)=v^{-1/2}\Theta_z(1/v)$ at $v=1$ (justified by locally uniform Gaussian
decay), we obtain
\[
 1=\sum_{(c,d)\ne(0,0)}(2\pi Q_z(c,d)-1)e^{-\pi Q_z(c,d)}
 =\sum_{\gamma\in\Gamma_\infty\backslash\Gamma}w(\Im\gamma z).
\]
For the second equality, we group the nonzero rows as signed multiples of primitive rows. For $0<y\le1$ every term of $w$ is positive. Differentiating
$\vartheta(1/y)=\sqrt y\,\vartheta(y)$, where $\vartheta(y)=\sum_{m\in\Z}e^{-\pi m^2y}$, we
obtain
\[
 w(y)=1+2y^{3/2}\vartheta'(y)<1 .
\]
For $y\ge1$ every $y^{3/2}e^{-\pi m^2y}$, $m\ge1$, decreases, so $w(y)\ge w(1)>0$. Unfold first against $|f|$ by Tonelli, then against $f$ by absolute convergence. This proves \eqref{eq:unfold} for all $f\in L^1(X)$, including $f=1$.
\end{proof}

We record the estimate for small $y$ for later use. For fixed $B\ge1$, sufficiently large $T$ and
nonnegative $f\in L^1(X)$,
\begin{equation}\label{eq:bottom}
 \int_0^{1/(B\log T)}\int_0^1f(x+iy)\dd x\,\dd\omega
       \ll_B T^{-\pi B/4}\int_X f\dd A.
\end{equation}
Reversing the unfolding over the standard fundamental domain, we find that only primitive
rows with $Q_z(c,d)\ge B\log T$ contribute. Writing $z=x+iy$ there, we have $Q_z(0,\pm1)=1/y\le2/\sqrt3$, so $c=0$ is excluded for large $T$. Using $w(1/Q_z(c,d))\ll e^{-\pi Q_z(c,d)/2}$ and
$e^{-\pi Q_z(c,d)/2}\le T^{-\pi B/4}e^{-\pi Q_z(c,d)/4}$,
the truncated coset sum is
\[
 \ll T^{-\pi B/4}(1+\sqrt y)
       \sum_{c\ge1}e^{-\pi c^2y/4}
 \ll T^{-\pi B/4}.
\]
For every integer $b\ge0$, the first series for $y\le1$ and the formula with $\vartheta'$
for $y\ge1$ show that $(y\partial_y)^b w(y)$ is bounded. By \eqref{eq:unfold}, $\int V_j\dd\omega=1$ and $\int U_j\dd\omega=\int_X|u_j|^4\dd A$, so \eqref{eq:split} follows.

\subsection{Pairing identity}
Let
\[
 P(x+iy)=\sum_{n\ne0}c_n(y)e(nx)
\]
be real-valued and locally in $L^4$ on the period strip,
with an absolutely convergent Fourier series for each $y>0$. Call an ordered tuple $(n_1,n_2,n_3,n_4)$ with $n_i\ne0$ and
$\sum_i n_i=0$ unpaired if $n_i+n_k\ne0$ for every $i\ne k$.
Let $R(P;y)$ denote the sum of $\prod_{i=1}^4c_{n_i}(y)$ over all unpaired tuples. Then
\begin{equation}\label{eq:pair}
 U(P;y)-3V(P;y)^2=R(P;y)-3\sum_{n\ne0}|c_n(y)|^4 .
\end{equation}
Each of the three pairings contributes $V(P;y)^2$, and each pairwise intersection contributes $\sum_{n\ne0}|c_n(y)|^4$. The triple intersection is empty since $n=0$ is excluded. Inclusion--exclusion gives \eqref{eq:pair}.

\section{Fourier--Bessel estimates}\label{bs:section}

Put
\[
 q(x)=\sqrt{1-x^2}\quad (|x|<1),\qquad
 \mathcal H(x)=\operatorname{arcosh}(1/x)-q(x)\quad(0<x<1),
\]
and write $\delta_t=t^{-2/3}$. We need an absolute error bound for the Bessel approximation,
including at zeros of the leading sine, and an $L^4$ estimate
valid even when the transition region contains only one
Fourier index.
\subsection{A uniform approximation to the Bessel function}

\begin{lemma}\label{bs:kernel}
Let $t\ge2$. For $0<x<1$ with $tq(x)^3\ge1$ we have
\begin{equation}\label{bs:leading}
 B_t(tx)=W_t(x)+O(t^{-3/2}q(x)^{-7/2}),\qquad
 W_t(x)=\sqrt{\frac{2\pi}{tq(x)}}\sin(t\mathcal H(x)+\pi/4).
\end{equation}
For $|u-t|\le t^{1/3}$ one has $|B_t(u)|\ll t^{-1/3}$.
For $u=t+h>t$ one has
\[
 |B_t(t+h)|\ll[h(t+h)]^{-1/4}
     \exp(-c h^{3/2}/\sqrt{t+h})
\]
with an absolute $c>0$.
\end{lemma}
\begin{proof}
Put $a=\log x$, $\zeta=\mathcal H(x)$,
$F(a)=B_t(te^a)$ and $f(\zeta)=q(x)^{1/2}F(a)$.
The equation $F''+t^2q^2F=0$ (\cite[10.25.1]{DLMF}) becomes
\[
 \begin{gathered}
 f''(\zeta)+t^2f(\zeta)=-V(\zeta)f(\zeta),\\
 V(\zeta)=\frac{3}{4q^4}\left(\frac{\dd q}{\dd a}\right)^2
 -\frac{1}{2q^3}\frac{\dd^2q}{\dd a^2}
 =\frac{x^2(4+x^2)}{4q(x)^6}.
 \end{gathered}
\]
Its integral is
\begin{equation}\label{eq:mass-v}
 \mathcal E(x):=\int_{\mathcal H(x)}^\infty V(v)\dd v
 =\int_0^x\frac{u(4+u^2)}{4(1-u^2)^{5/2}}\dd u
 =\frac5{12q^3}-\frac1{4q}-\frac16 .
\end{equation}

By \cite[10.25.2, 10.27.4]{DLMF}, for fixed $t$ as $x\to0^+$,
$K_{it}(tx)=\Re\{\Gamma(it)(tx/2)^{-it}\}+O_t(x^2)$,
also after one $x\partial_x$ derivative. Using
$\zeta=\log(2/x)-1+O(x^2)$ and
$\partial_\zeta=-q^{-1}x\partial_x$, we obtain
\[
 \begin{gathered}
 f^{(m)}(\zeta)=\Re\big((it)^m C_te^{it\zeta}\big)+O_t(x^2),
 \quad m=0,1,\\
 C_t=e^{\pi t/2}\Gamma(it)e^{it(1-\log t)}.
 \end{gathered}
\]
Define $g$ by the first identity below. The ODE and expansion give
\begin{equation}\label{eq:amplitude}
 \begin{aligned}
 g(\zeta)&=e^{-it\zeta}\big(f(\zeta)+f'(\zeta)/(it)\big),\\
 f(\zeta)&=\Re(g(\zeta)e^{it\zeta}),\\
 g'(\zeta)&=\frac{i}{t}e^{-it\zeta}V(\zeta)f(\zeta),\qquad
 g(\infty)=C_t .
 \end{aligned}
\end{equation}
Since $|g'|\le V|g|/t$, Gr\"onwall's inequality, applied towards decreasing $\zeta$, gives
\[
 |g(\zeta)|\le|C_t|e^{\mathcal E(x)/t},\qquad
 |g(\zeta)-C_t|\le\int_\zeta^\infty|g'(v)|\dd v
 \le|C_t|(e^{\mathcal E(x)/t}-1).
\]
For $tq(x)^3\ge1$, \eqref{eq:mass-v} gives
$\mathcal E(x)/t\le5/12$, so
$|g(\zeta)-C_t|\ll |C_t|\mathcal E(x)/t$.
Stirling's formula \cite[5.11.1]{DLMF} gives
$C_t=(2\pi/t)^{1/2}e^{-i\pi/4}(1+O(t^{-1}))$.
Thus, by \eqref{eq:amplitude},
\begin{equation}\label{eq:amplitude-bounds}
 |f|+|f'|/t\le\sqrt2|g|\ll t^{-1/2},\qquad
 |g'|\ll t^{-3/2}V ,
\end{equation}
for $tq(x)^3\ge1$. Dividing by $\sqrt q$ and using $\cos(t\zeta-\pi/4)=\sin(t\zeta+\pi/4)$,
we obtain
\eqref{bs:leading}. The exact amplitude $g$ is used in
Section~\ref{sec:strips}.

In the integral representation \cite[10.32.9]{DLMF}, shift the line to $\Im v=\pi/2-d$, $0<d<\pi/2$; the vertical sides vanish by exponential decay. Parametrizing
the shifted line by real $v$ and using $\cosh v\ge1+v^2/2$, we obtain
\begin{equation}\label{eq:contour}
 |B_t(u)|\le \sqrt{\frac{\pi}{2u\sin d}}\,\exp(td-u\sin d).
\end{equation}
For $|u-t|\le t^{1/3}$ take $d=t^{-1/3}$. Then $u\asymp t$, $u\sin d\gg t^{2/3}$ and $td-u\sin d\le |t-u|d+ud^3/6\ll1$. For $u=t+h>t$ take $d=\arccos(t/u)$. Now $u\sin d=\sqrt{u^2-t^2}\ge\sqrt{hu}$ and
\[
 u\sin d-td
 =\int_t^u\frac{\sqrt{v^2-t^2}}v\dd v
 \ge \int_t^u\sqrt{\frac{v-t}{u}}\dd v
 =\frac{2h^{3/2}}{3\sqrt u}.
\]
This proves the last bound with $c=2/3$.
\end{proof}
In particular, for any fixed $\alpha>1$,
\begin{equation}\tag{3.5a}\label{eq:far-tail}
 |B_t(u)|\ll_\alpha e^{-c_\alpha u}\qquad(u\ge\alpha t)
\end{equation}
with $c_\alpha>0$.

For $0<x\le1-\delta_t$ we have $q(x)^2\ge\delta_t$ and hence $tq(x)^3\ge1$. Thus \eqref{bs:leading} gives
\[
 |B_t(tx)|+|W_t(x)|\ll(tq)^{-1/2},\qquad
 t\big||B_t(tx)|^2-|W_t(x)|^2\big|\ll t^{-1}q^{-4}.
\]
Integrating these bounds and the transition and tail bounds in Lemma~\ref{bs:kernel}, we
obtain
\begin{equation}\label{eq:K4}
 \begin{aligned}
 \int_0^\infty |B_t(tx)|^4\dd x
   &\ll t^{-2}\log(2t),\\
 \int_{1-\delta_t}^\infty |B_t(tx)|^4\dd x
   &\ll t^{-2}.
 \end{aligned}
\end{equation}
Integrate $O(t^{-2}/(1-x^2))$ up to $1-\delta_t$ and $O(t^{-4/3})$ across the transition. On
$1+\delta_t\le x\le2$, the substitution $v=t^{2/3}(x-1)$ gives a contribution
$O(t^{-2}\int_1^\infty e^{-cv^{3/2}}\dd v/v)$. For $x\ge2$, the remaining contribution is
exponentially small.

\subsection{The fourth moment of the approximation error}

Fix a smooth nondecreasing function $\Theta$ with
$\Theta(s)=0$ for $s\le0$ and $\Theta(s)=1$ for $s\ge1$.
For $\delta_t\le m\le b\le1/4$, put
\[
 \chi_{b,m}(x)=\Theta(x/b-1)\Theta((1-x)/m-1).
\]
For $n\ne0$ put $x_n=2\pi|n|y/t$. In \eqref{eq:fourier}, replace $B_t(tx_n)$ by $W_t(x_n)\chi_{b,m}(x_n)$ on $b\le x_n\le1-m$ and by zero elsewhere. Denote the resulting polynomial by $P_{b,m}$. The dependence of $P_{b,m}$ on $j$ is suppressed.

For a function $f$ put
\[
 \|f\|_{4,Y}^4=\int_Y^\infty\int_0^1|f(x+iy)|^4\dd x\,\dd\lambda.
\]
\begin{proposition}\label{bs:cut}
Uniformly for $y_0/4\le Y\le t$ and $\delta_t\le m\le b\le1/4$,
\begin{align}
 \|u_j\|_{4,Y}^4 &\ll_* t^{-1}+Y^{-1}+Y^{-2},\label{bs:cusp}\\
 \|u_j-P_{b,m}\|_{4,Y}^4
 &\ll_* t^{-1}+(m+b^2)/Y+(\sqrt m+b)/Y^2,\label{bs:cutoff}\\
 \int_Y^\infty\sum_{n\ne0}|c_n(y)|^4\dd\lambda&\ll_*t^{-1},\label{bs:overlap}
\end{align}
where $c_n(y)$ are the Fourier coefficients of $P_{b,m}$.
For the sharp upper cutoff with $\delta_t\le m\le1/4$, use $W_t(x_n)$ on $0<x_n\le1-m$ and zero elsewhere. Then \eqref{bs:cutoff} holds without the terms involving $b$, and \eqref{bs:overlap} holds for the resulting coefficients.
\end{proposition}
\begin{proof}
By \eqref{eq:far-tail} and $|\lambda_j(n)|\le2n$, the tail
$2\pi|n|Y\ge2t$ converges absolutely in $\|\cdot\|_{4,Y}$,
so finite sums suffice. On $B\le y\le2B$, $B\ge Y$, put
$z=y/B$, $R=t/(2\pi B)$ and $x_n=nz/R$ for $n>0$.
By the $L^4$ triangle inequality, separate the two signs
of $n$ (reindexing the negative indices by $x\mapsto-x$).
After removing $s_j^{1/2}\sqrt y$ and the parity factor, write
\[
 a_n=\lambda_j(n)
 \begin{cases}
 B_t(tx_n)-W_t(x_n)C(x_n),&0<x_n\le1-\delta_t,\\
 B_t(tx_n),&x_n>1-\delta_t.
 \end{cases}
\]
Here $C=0,\chi_{b,m},\mathbf1_{(0,1-m]}$ for $u_j$, the smooth
error and the sharp error, respectively.
Below the transition split $B_t-W_tC=(B_t-W_t)+W_t(1-C)$.
Extend the coefficients by zero. Parseval gives
\[
 \int_0^1\left|\sum_n a_ne(nx)\right|^4\dd x
 =\sum_{n,h,a}\overline{a_na_{n+h+a}}a_{n+h}a_{n+a}.
\]
The factor from integration in the height variable is $s_j^2 B\ll_* B$, since
$y^2\dd\lambda=B\dd z$. For fixed $h,a$ and $1\le L\ll T\log T$,
H\"older and \eqref{eq:grs}, using injectivity of each index in $n$,
give
\begin{equation}\label{bs:shift}
 \sum_{\substack{n\\1\le n,n+h+a,n+h,n+a\le L}}
 |\lambda_j(n)\lambda_j(n+h+a)\lambda_j(n+h)\lambda_j(n+a)|
 \ll_* L .
\end{equation}
This also covers repeated indices.

By the $L^4$ triangle inequality, treat the two exponentials
in $W_t$ separately. On
$1/2<x_n<1$, $\delta\le1-x_n\le2\delta$, $\delta\ge\delta_t$,
allow further interval restrictions and factors of $x_n$ with
uniformly bounded supremum and variation, including the cutoff
and its complement. Since $q(x_n)^{-1/2}$ is increasing in $z$ and
$O(\delta^{-1/4})$, the product of four amplitudes has supremum
and variation $O(t^{-2}\delta^{-1})$.
All indices are at most $R$, $|h|,|a|\ll\delta R$, and the common
$z$ interval for fixed indices has length $O(\delta)$.
For $ha=0$ there are $O(1+\delta R)$ shift pairs.
By \eqref{bs:shift} their contribution is
\[
 \ll_* B t^{-2}\delta^{-1}\cdot\delta R(1+\delta R)
 \ll t^{-1}+\delta/B .
\]
The term $1$ includes bands containing only one index.

For $ha\ne0$, the phase, up to sign, is
\[
 \Phi(z)=t\bigl(\mathcal H(x_{n+h})+\mathcal H(x_{n+a})
 -\mathcal H(x_n)-\mathcal H(x_{n+h+a})\bigr).
\]
Using $x\mathcal H'(x)=-q(x)$ and $q''=-q^{-3}$, we obtain
\begin{equation}\label{bs:rectangle}
 |\Phi'(z)|=\frac{t|ha|z}{R^2}
 \int_0^1\!\int_0^1 q\left(\frac{z(n+uh+va)}R\right)^{-3}\dd u\dd v .
\end{equation}
The intermediate argument is a convex combination of the four
arguments even for negative shifts. Thus $|\Phi'|$ increases
and is $\gg t|ha|/(R^2\delta^{3/2})$.
Integrate the bounded-variation amplitude against
$(i\Phi')^{-1}\dd(e^{i\Phi})$, including both endpoints. The sum of $1/|ha|$ over
$0<|h|,|a|\le R$ is $O(\log^2(2+R))$, so \eqref{bs:shift} gives
\[
 \ll_* \frac{B}{t^2\delta}\,\frac{R^2\delta^{3/2}}{t}\,R
 \ll\frac{\sqrt\delta}{B^2}.
\]
For $0<x_n\le\beta\le1/2$, the index is at most $\beta R$.
A nonempty band has $\beta R\ge1$; the amplitude bound is
$O(t^{-2})$ and the integral in \eqref{bs:rectangle} is at least
one. The two cases together give
\[
 \ll_* Bt^{-2}\left((\beta R)^2+\frac{R^2}{t}\,\beta R\right)
 \ll \frac{\beta^2}{B}+\frac{\beta}{B^2}.
\]

For the kernel error, transition and tail, Cauchy--Schwarz and
Parseval give, when $S=\sum a_ne(nx)$ has at most $M$ terms,
\begin{equation}\label{eq:sparse}
 \int_0^1|S|^4\dd x\le M^2\sum|a_n|^4.
\end{equation}
A band of width $O(\delta)$ in $1/2\le x_n\le2$ has
$O(1+\delta R)$ indices at fixed $z$, and for each index the admissible $z$-interval has
length $O(\delta)$. If the kernel error is bounded by $E$, the contribution of the band by
\eqref{eq:sparse} and \eqref{eq:grs} is
$O_*(t\delta E^4(1+\delta R)^2)$: the factor $t\delta$ comes
from $B\cdot R\cdot\delta$, using the height factor $B$ and
$\sum_{n\le2R}|\lambda_j(n)|^4\ll_*R$.
In the transition use $\delta=\delta_t$, $E\ll t^{-1/3}$.
At distance $\asymp\delta$ below and above it (up to $x_n=2$),
Lemma~\ref{bs:kernel} gives respectively
\[
 E\ll t^{-3/2}\delta^{-7/4},\qquad
 E\ll t^{-1/2}\delta^{-1/4}e^{-ct\delta^{3/2}}.
\]
With $v=\delta/\delta_t\ge1$,
$1+\delta R\le v(1+\delta_t R)$, so these contributions are
\[
 O_*\big(t^{-1}(1+\delta_t R)^2v^{-4}\big),\qquad
 O_*\big(t^{-1}(1+\delta_t R)^2v^2 e^{-cv^{3/2}}\big).
\]
Including the transition, the sum is
$\ll_* t^{-1}(1+\delta_tR)^2\ll t^{-1}+t^{-1/3}/B^2$.
For $x_n\le1/2$ the contribution of the error is $\ll_*Bt^{-6}R^3$.
For $x_n\ge2$, \eqref{eq:far-tail}, $2\pi ny\ge2t$,
$Y\ge y_0/4$ and $|\lambda_j(n)|\le2n$ give a negligible tail
after retaining both $e^{-c't}$ and $e^{-c'ny}$ and integrating
to infinity.

Below the transition the complement of the smooth cutoff is
supported in $x_n\le2b$ or $1-x_n\le2m$. Use the preceding
bounds with $\beta=2b$ and $\delta\le2m$, and
$t^{-1/3}\le\sqrt m$. The cutoff vanishes for
$|1-x_n|\le\delta_t$. Thus, by the triangle inequality over
$O(\log T)$ bands,
\[
 \int_B^{2B}\!\int_0^1|u_j-P_{b,m}|^4\dd x\dd\lambda
 \ll_* t^{-1}+\frac{m+b^2}{B}+\frac{\sqrt m+b}{B^2}.
\]
Sum over $[B,2B)$, $B=2^lY\le t/\pi$; the tail was treated
above. This proves \eqref{bs:cutoff}. The sharp cutoff removes
the $b$-terms, with its endpoint immaterial in the integral.
Taking $\beta=1/2$ and summing over all bands, we obtain \eqref{bs:cusp}.

For either approximation $P=\sum_{n\ne0}c_n(y)e(nx)$,
put $x=2\pi|n|y/t$. Then
\[
 \int_Y^\infty\sum_{n\ne0}|c_n(y)|^4\dd\lambda\ll_*\frac1t\sum_{1\le n\le t/(2\pi Y)}
 \frac{|\lambda_j(n)|^4}{n}
 \int_0^{1-m}\frac{\dd x}{1-x^2}\ll_*t^{-1}
\]
by \eqref{eq:grs} and partial summation.
\end{proof}

Since the standard fundamental domain lies in $y\ge\sqrt3/2$, periodicity and \eqref{bs:cusp} at $Y=\sqrt3/2$ give
\begin{equation}\label{eq:globalL4}
 \int_X(1+|u_j|^4)\dd A\ll_*1.
\end{equation}

\subsection{Phase derivative bounds}\label{sec:roots}
For an unpaired tuple, let $c=\alpha z$ with $\alpha>0$ fixed.
Order the absolute indices as $n_1\ge n_2\ge n_3\ge n_4$,
relabeling the Fourier signs $\varepsilon_i$ and Bessel signs $\sigma_i$ accordingly. In a relation between two sums of two indices, the largest and
smallest lie on the same side (otherwise there is an opposite pair); the only other possibility is $n_1=n_2+n_3+n_4$.
In the first case put $\delta=1$, in the second $\delta=-1$.
Set
\[
 \begin{gathered}
 (x_1,x_2,x_3,x_4)=c(n_1,n_2,n_3,\delta n_4),\qquad
 x_1+x_4=x_2+x_3,\\
 d=x_1-x_2,\quad e=x_1-x_3.
 \end{gathered}
\]
Thus $x_1>x_2\ge x_3\ge|x_4|>0$ and $0<d\le e$.
For $x_1<1$ put $(r,s,p,R)=(q(x_1),q(x_2),q(x_3),q(x_4))$,
so $r\le s\le p\le R$, and
\[
 \phi=t\sum_i\sigma_i\mathcal H(|x_i|),\quad
 D=\sum_i\sigma_iq(x_i),\qquad \phi'=-tD/z.
\]
For $x_4>0$, $de=c^2|n_1n_4-n_2n_3|$ appears in
\cite[Lemmas~3.1--3.2]{Ki}. For either sign of $x_4$, the factor $d(d+e)\asymp de$ in
\cite[Proposition~6.1]{AdveHammonds} gives $s+p-r-R\gg de$
by concavity; see also \cite[Lemma~18, (25)]{NelsonKi}.
The double-difference identity underlying \eqref{bs:rectangle}
gives the further factor $(sR^2)^{-1}$ and relative derivative bounds.

\Needspace{11\baselineskip}
\begin{lemma}\label{lem:relative}
Let $t>0$ be fixed, and let $x_i=x_i(z)$ be fixed real
multiples of $z>0$ satisfying
\[
 0<|x_4|\le x_3\le x_2<x_1<1,\qquad
 x_1+x_4=x_2+x_3.
\]
With $d,e,r,s,p,R,D,\phi$ defined as above,
for any choice $\sigma_i\in\{-1,1\}$ we have
\begin{equation}\label{eq:roots}
 |D|\ge\frac{de}{sR^2},\qquad
 \frac{(rspR)^{-1/2}}{|D|}\ll\frac{R}{de}\sqrt{\frac sr}
 \ll\frac1{de\sqrt r}.
\end{equation}
For every integer $m\ge0$, with derivatives in $z$,
\begin{equation}\label{eq:rel}
 \frac{|\phi^{(m+1)}|}{|\phi'|}+|\phi'|\,|(1/\phi')^{(m)}|
 \le 2m!\left(\frac{50}{zr^2}\right)^m .
\end{equation}
\end{lemma}

\begin{proof}
Put $L_0=s+p-r-R$, $v=x_1-\alpha d-\beta e$ and $g=-q''=q^{-3}$. Since $x_4=x_1-d-e$ and $g''(v)=3(1+4v^2)q(v)^{-7}>0$, two integrations followed by Jensen's inequality in $\alpha$ give
\[
 \frac{L_0}{de}=\int_0^1\!\!\int_0^1 g(v)\dd\alpha\dd\beta
 \ge\int_0^1g(x_2+d/2-\beta e)\dd\beta .
\]
The argument on the right is $(x_3+x_4)/2+(1-\beta)e\ge0$. We use that $g$ increases on $[0,1)$. If $x_4>0$, drop $d/2$ and integrate using
$(x/q(x))'=g(x)$. Then
\[
 \frac{L_0}{de}\ge\frac{x_2/s-x_4/R}{e},
 \qquad
 sR^2\frac{x_2/s-x_4/R}{e}-1
 =\frac{x_4}{e}(1-x_2x_4-sR)\ge0
\]
by Cauchy--Schwarz for the unit vectors $(x_2,s)$
and $(x_4,R)$.

If $x_4<0$, drop only $(x_3+x_4)/2$.
Since $e=x_2-x_4<1$ and $x_2\ge|x_4|$,
we have
\[
 1-e^2\le s^2-3x_4^2\le s^2R^4.
\]
Thus $\int_0^1g((1-\beta)e)\dd\beta
=1/q(e)\ge1/(sR^2)$.

Let $\mathcal N=\{i:\sigma_i=-1\}$. Reverse all signs if necessary so that $|\mathcal N|\le2$ and $1\in\mathcal N$ when $|\mathcal N|=2$. Writing $14$ for $\{1,4\}$ and similarly for the other pairs, we have $D=L_0+2b$ with $b$ given by the table.
\[
 \begin{array}{c|ccc|ccccc}
 \mathcal N&14&13&12&4&3&2&1&\varnothing\\ \hline
 b&0&R-p&R-s&r&r+(R-p)&r+(R-s)&R&r+R
 \end{array}
\]
All entries $b$ are nonnegative. Hence $|D|\ge L_0$ for the original signs, and $|D|\ge2r$ if at least three signs agree. Also $R^2-p^2=d(x_3+x_4)\le s^2-r^2$, so $R\le\sqrt2p$. Now $sR^2/\sqrt{rspR}=R\sqrt{s/r}\sqrt{R/p}$ gives the amplitude bound in \eqref{eq:roots}.

For \eqref{eq:rel} fix the real center $z$ and take $\lambda=1+w$, $w\in\mathbb C$, $|w|\le r^2/25$. For real $\tau$ with $|\tau|\le x_1$ we have $q(\tau)\ge r$ and
\[
 q(\lambda\tau)=q(\tau)(1-\Delta_\tau)^{1/2},\qquad
 \Delta_\tau=\frac{(2w+w^2)\tau^2}{q(\tau)^2},\qquad
 |\Delta_\tau|\le\frac{51}{625}<\frac1{12}.
\]
The branch positive at $w=0$ is analytic on a common neighborhood of the closed disk. Write $D(\lambda),L(\lambda)$ for $D,L_0$ with $x_i$ replaced by $\lambda x_i$. Integrating
derivatives of $u\mapsto q(\lambda u)$ over fixed real intervals, we obtain
\[
 \frac{L(\lambda)}{\lambda}
 =de\int_0^1\!\!\int_0^1\frac{\lambda}{q(\lambda v)^3}\dd\alpha\dd\beta,\qquad
 \frac{q(\lambda x_4)-q(\lambda x_j)}{\lambda}
 =\int_{|x_4|}^{x_j}\frac{\lambda u}{q(\lambda u)}\dd u
 \quad(j=2,3).
\]
Choose the overall sign from the table so that $D(1)>0$. Then $D(\lambda)/\lambda$ is a nonnegative linear combination of these integrals and $q(\lambda x_i)/\lambda$. If $x_j=|x_4|$, the corresponding integral vanishes identically. Each integrand or root term is its value at $\lambda=1$ times $\lambda^\kappa(1-\Delta_\tau)^\nu$, where the two integrands and the root term correspond, respectively, to
\[
 (\tau,\kappa,\nu)=(v,1,-3/2),\quad (u,1,-1/2),\quad (x_i,-1,1/2).
\] For $|\kappa|\le1$, $|\nu|\le2$ the binomial coefficients of order $n$ have moduli at most $1$ and $n+1$, respectively. Bounding the nonconstant terms of the product absolutely gives
\begin{equation}\label{eq:real}
 \left|\lambda^\kappa(1-\Delta_\tau)^\nu-1\right|
 \le\frac{1}{(1-|w|)(1-|\Delta_\tau|)^2}-1
 \le\frac{29}{121}<\frac14 .
\end{equation}
The nonnegative weights at the center have total mass $D(1)$. Hence
\[
 \left|\frac{\phi'(z\lambda)}{\phi'(z)}-1\right|
 =\frac{|D(\lambda)/\lambda-D(1)|}{D(1)}\le\frac14 .
\]
Thus $3/4\le|\phi'(z\lambda)/\phi'(z)|\le5/4$, and Cauchy's estimate for $F=\phi',1/\phi'$ in this disk gives $z^m|F^{(m)}(z)|/m!\le2|F(z)|(25/r^2)^m$, which implies \eqref{eq:rel} for $m\ge1$ (and $m=0$ is immediate). The same argument applies to $q(\lambda x_i)^{-1/2}$ by \eqref{eq:real} with $\kappa=0$, $\nu=-1/4$.
\end{proof}

The factor $r^{-2}$ in \eqref{eq:rel} is necessary already for $m=1$.
Fix $0<u<1/3$, take $(x_i)=z(1-u,1-2u,1-2u,1-3u)$ and $D=2s-r-R$.
Using $z\frac{d}{dz}q(x_i)=q(x_i)-q(x_i)^{-1}$ at $z=1$, we obtain
\[
 z\phi''/\phi'=\frac{1/r+1/R-2/s}{2s-r-R}\asymp r^{-2},
\]
since $(r,s,R)/\sqrt{2u}\to(1,\sqrt2,\sqrt3)$ as $u\to0^+$.

\section{The individual strip estimate}\label{sec:strips}

We prove Theorem~\ref{prop:strip} by using bounded-variation
amplitudes and the Bessel equation near a turning point.
For an interval $J$ write
$\|b\|_{\rm BV(J)}=\sup_J|b|+\operatorname{Var}_J b$,
where $\operatorname{Var}_J$ is total variation; omit $J$
when it is clear.

\begin{lemma}\label{lem:bv}
On $0<x\le1-\delta_t$ we have
\begin{equation}\label{eq:bv}
 B_t(tx)=t^{-1/2}q(x)^{-1/2}
   \sum_{\pm} b_\pm(x)e^{\pm it\mathcal H(x)},\qquad
 \|b_\pm\|_{\rm BV((0,1-\delta_t])}\ll1.
\end{equation}
Moreover,
\[
 \|B_t(t\cdot)\|_{\rm BV([1-\delta_t,\infty))}\ll t^{-1/3},\qquad
 \sup_{x\ge1-\delta_t}|x\partial_x B_t(tx)|\ll t^{1/3}.
\]
\end{lemma}
\begin{proof}
With $g$ from \eqref{eq:amplitude}, put $b_+(x)=\tfrac12\sqrt t\,g(\mathcal H(x))$, $b_-=\overline{b_+}$. The bounds of Section~3.1 and $q(1-\delta_t)^2\ge\delta_t$ give
\[
 \operatorname{Var}(b_+)\le\frac{\sqrt t}{2}
 \int_{\mathcal H(1-\delta_t)}^\infty|g'(v)|\dd v
 \ll1,
\]
and $\sup|b_+|\ll1$, proving \eqref{eq:bv}.

Put $a=\log x$, $F(a)=B_t(te^a)$. On $[\log(1-\delta_t),0]$, Lemma~\ref{bs:kernel} gives $|F|\ll t^{-1/3}$, and the ODE gives $|F''|\ll t$. The mean value theorem and integration on this interval of length $\asymp\delta_t$ give $|F'|\ll t^{1/3}$ and $\operatorname{Var} F\ll t^{-1/3}$.

For $a\ge0$, $(F^2)''=2(F')^2+2t^2(e^{2a}-1)F^2\ge0$ and $F^2\to0$, so $F^2$ is nonincreasing. A zero would force $F$ to vanish thereafter, contrary
to uniqueness for the differential equation. Thus $F$ has fixed sign and variation $|F(0)|\ll t^{-1/3}$. Since $F''=t^2(e^{2a}-1)F$ has the sign of $F$, $|F'|$ decreases as well, giving $|F'(a)|\le|F'(0)|\ll t^{1/3}$.
\end{proof}

\emph{An oscillatory integral with a bounded-variation amplitude.}
Let $k\in\{3,4\}$, $\sigma_i=\pm1$, $a_i>0$ be fixed, and
$a_i z\le1-\delta_t$ on an interval $J\subset[1,2]$.
Put $\Phi=t\sum_{i=1}^k\sigma_i\mathcal H(a_i z)$ and
$A=\prod_{i=1}^k q(a_i z)^{-1/2}$. If $\Phi'$ never vanishes,
then every $b$ of bounded variation on $J$ satisfies
\begin{equation}\label{eq:bvtest}
 \left|\int_J b A e^{i\Phi}\dd z\right|
 \le 22\|b\|_{\rm BV}\sup_J\frac{A}{|\Phi'|}.
\end{equation}
\emph{Proof of \eqref{eq:bvtest}.}
Neither $\Phi'$ nor $A/|\Phi'|$ need be monotone. We bound the
number of interval components of each superlevel set of $A/|\Phi'|$
by eliminating the square roots and then integrate over the level.
By exhaustion take $J$ compact. Write $v=z^2$, $Q_i=q(a_i z)$
and $W=A/|\Phi'|$. Since $\Phi'=-(t/z)\sum_i\sigma_i Q_i$,
$W=h>0$ forces the all-positive sign factor to vanish in
\[
 \prod_{\boldsymbol\epsilon}
 \left[v-h^2t^2\Big(\sum_i\sigma_i\epsilon_i Q_i\Big)^2
                      \prod_i(\epsilon_i Q_i)\right].
\]
Use all sign vectors for $k=3$ and those with $\epsilon_1=1$
for $k=4$. The product is invariant under independent sign
changes of the $Q_i$: when $k=4$, replacing
$\boldsymbol\epsilon$ by $-\boldsymbol\epsilon$ restores
$\epsilon_1=1$ without changing a factor. The eight factors
have weighted degree at most $k+2$ (weight $2$ on $v$, $1$
on $Q_i$). Substituting $Q_i^2=1-a_i^2v$, we obtain a polynomial
in $v$ of degree at most $4(k+2)$, nonzero since at
$v=(\max_i a_i)^{-2}$ it equals $v^8>0$, including repeated
$a_i$. For $k=3$ the degree is at most $20$. For $k=4$,
the three factors with $\sum_i\sigma_i\epsilon_i=0$ are
$v+O(v^2)$ at zero; divide out $v^3$ to leave degree at most
$21$. Thus $W=h$ has at most $21$ solutions.

Let $M=\max_J W$ and $S_h=\{z\in J:W(z)\ge h\}$.
For $0<h<M$ there are at most $11$ interval components
apart from isolated points, since $m$ such components give
at least $2m-2$ endpoints with $W=h$. As $\Phi'$ has fixed
sign, $A=|\Phi'|\int_0^M\mathbf1_{S_h}\dd h$ and Fubini give
\[
 \left|\int_J b A e^{i\Phi}\dd z\right|
 \le\int_0^M\left|\int_{S_h}b\,\dd(e^{i\Phi})\right|\dd h.
\]
Integration by parts with one-sided traces gives the bound $2\sup_J|b|+\Var_I b$ on each
component $I$, hence at most $22\sup_J|b|+\Var_J b$ in total. This proves \eqref{eq:bvtest}.

\Needspace{8\baselineskip}
\begin{lemma}[Fourier--Bessel strip estimate]\label{lem:fbstrip}
Let $T<t\le11T/10$, and let
\[
 f(x+iy)=\sqrt y\sum_{n\ne0}a_n B_t(2\pi|n|y)e(nx),
 \qquad a_{-n}=\overline{a_n},
\]
with $B_t$ as in \eqref{eq:fourier}. Suppose that
\[
 \sum_{1\le n\le L}|a_n|^4\ll_\epsilon t^\epsilon L
 \qquad(1\le L\le2t)
\]
for every $\epsilon>0$, and that $|a_n|\ll(t|n|)^{A_0}$ for all
$n\ne0$ and some fixed $A_0>0$. The coefficients may depend on $t$.
For $T^{1/2}\le B\le T$ and every subinterval $J_y\subset[B,2B]$,
\[
 \left|\int_{J_y}R(f;y)\dd\lambda\right|
 \ll_\epsilon t^\epsilon\left(B^{-2}+t^{-7/12}B^{-5/4}\right).
\]
In particular, uniformly for $T^{1/2}\le Y<Z\le\infty$,
\begin{equation}\label{eq:fbcomparison}
 \left|\int_Y^Z\left(U(f;y)-3V(f;y)^2\right)\dd\lambda\right|
 \ll_\epsilon t^{-1+\epsilon}.
\end{equation}
The constants may also depend on the coefficient bounds and $A_0$.
\end{lemma}
\begin{proof}
The expansion converges absolutely and locally uniformly by
\eqref{eq:far-tail} and polynomial coefficient growth, and is
real by the coefficient symmetry. Thus \eqref{eq:pair} applies.
Above $y>T$ the contribution is exponentially small, also for
$V(f;y)^2\le U(f;y)$. Assume $Y\le T$. By \eqref{eq:K4}, partial summation and
the fourth-moment assumption, the integrated overlap is
\[
 \ll\sum_{1\le n\le T/Y}\frac{t|a_n|^4}{n}
 \int_0^\infty |B_t(tx)|^4\dd x+O(T^{-100})\ll_*T^{-1}.
\]
Terms with $n>T/Y$ are negligible by \eqref{eq:far-tail}.

For $J_y\subset[B,2B]$, $T^{1/2}\le B\le T$, put
$z=y/B$, $J=B^{-1}J_y$ and $N=t/(2\pi B)$. Use the signed
coordinates of Section~\ref{sec:roots}, so $x_1=n_1z/N$,
with common factor $B$ from $y^2\dd\lambda=B\dd z$.
For $x_1>2$, \eqref{eq:far-tail} bounds the largest factor by
$O(e^{-c(t+n_1B)})$;
polynomial growth and $O(n_1^2)$ tuples per largest index
give a negligible contribution. Restrict to $x_1\le2$, so
$n_1\le2N$. The largest index $n=n_1$ is unique. Write
$u=n-n_2$, $v=n-n_3$, hence $d=zu/N$, $e=zv/N$,
$1\le u\le v<n$, and $0<n_4=|n-u-v|\le n-v$.
There are $O(1)$ choices of signs and order. For fixed $u,v$,
H\"older gives
\begin{equation}\label{eq:stripholder}
 \sum_n |a_n a_{n-u}a_{n-v}a_{|n-u-v|}|\ll_* N
\end{equation}
as in \eqref{bs:shift}, using the fourth-moment assumption:
the first three index maps are injective and the last is at
most two-to-one.
This holds for $1\le2N\le2t$ independently of $B$; for
$2N<1$ the sum is empty.

\emph{Four oscillating factors.}
On $J'\subset[1,2]$ where $x_1\le1-\sigma$,
$\delta_t\le\sigma\le1/4$, let $\phi$ be as in
Section~\ref{sec:roots} and $A=(rspR)^{-1/2}$. By
$\phi'=-tD/z$ and \eqref{eq:roots},
$\phi'\ne0$ and $A/|\phi'|\ll N^2R\sqrt{s/r}/(tuv)$,
using $de=z^2uv/N^2$.
For $\|b\|_{\rm BV(J')}\ll1$, including the product of the
four amplitudes of Lemma~\ref{lem:bv}, \eqref{eq:bvtest}
and $r^2\ge\sigma$ give
\begin{equation}\label{eq:four-bv}
 t^{-2}\left|\int_{J'} b A e^{i\phi}\dd z\right|
 \ll t^{-2}\sup_{J'}\frac{A}{|\phi'|}
 \ll t^{-3}\sigma^{-1/4}\frac{N^2}{uv}.
\end{equation}
This holds for every $N>0$ under the cutoff. Now
$B\ge T^{1/2}$ gives $N\ll t^{1/2}$.
With $\omega=1-x_1^2$, $c_0=1/100$, split at
$\omega=\pm c_0d$; each cut occurs at most once since
$\omega/d$ decreases. If $\omega<-c_0d$ and $x_1\le2$,
then $x_1-1\gg1/N$ and the largest factor is
$O(e^{-c'tN^{-3/2}})$, negligible since
$tN^{-3/2}\gg t^{1/4}$. If $\omega\ge c_0d$, then
$1-x_1\gg1/N\gg\delta_t$ and $s^2\le r^2+2d\ll r^2$.
The middle expression in \eqref{eq:four-bv} is then
$\ll t^{-3}N^2/(uv)$ by \eqref{eq:roots}.

\emph{Crossing the turning point.}
On $|\omega|\le c_0d$, retain $B_t(tx_1)$ without asymptotic approximation.
Since $|1-x_1|\le c_0d$ and
$d\ge1/N\gg\delta_t$, we have
$1-|x_i|>\delta_t$ for $i=2,3,4$.
Since $d=x_3-x_4\le2x_3$ and $x_1\ge1-c_0d$, we have $x_1+x_2\ge x_1+x_3\ge1$.
Thus $s^2=\omega+d(x_1+x_2)\asymp d$ and
$p^2=\omega+e(x_1+x_3)\asymp e$, with lower bounds $(1-c_0)d$ and $(1-c_0)e$.
Since $0\le R^2-p^2=d(x_3+x_4)\le2d$,
we have $R^2\asymp e$ and $R\le2p$.
For $S=\sigma_2s+\sigma_3p+\sigma_4R$ with $\sigma_i\in\{-1,1\}$, the bound $sp\ge(1-c_0)d$
gives
\[
 (s+p-R)(s+p+R)=\omega+2de+2sp\ge3sp/2.
\]
Since $s+p+R\le4p$, we get $s+p-R\ge3s/8>0$. As $s\le p\le R$, the minimum of $|S|$ over the signs is $s+p-R$. Since
$S^2\ge9(1-c_0)d/64>2c_0d$, we obtain
$H_0=S^2-\omega\asymp S^2\gg d$. Write $\mathcal L=z\partial_z$, $F=B_t(tx_1)$ and $G_0=\mathcal LF/t$. By \eqref{eq:bv}, the product of the other three Bessel factors
is a sum of terms $t^{-3/2}a e^{i\Phi}$, where
\[
 a=\frac{\prod_{i=2}^4 b_{\sigma_i}(|x_i|)}{\sqrt{spR}},
 \qquad
 \Phi=t\sum_{i=2}^4\sigma_i\mathcal H(|x_i|).
\]
Set $Q_0=za/H_0$ and $P_0=iSQ_0$ ($z$ converts $\dd z/z$ to $\dd z$). Using $\mathcal L\Phi=-tS$, $\mathcal LF=tG_0$ and $\mathcal LG_0=-t\omega F$, we obtain
\[
 \mathcal L\big[e^{i\Phi}(P_0 F+Q_0G_0)\big]
 =e^{i\Phi}\big(tzaF+F\mathcal LP_0+G_0\mathcal LQ_0\big).
\]
Put $r_0=(|\omega|+\delta_t)^{1/2}\ll\sqrt d$.
We have
\[
 |F|\ll t^{-1/2}r_0^{-1/2},\qquad
 |G_0|\ll t^{-1/2}r_0^{1/2}.
\]
For $x_1\le1-\delta_t$, put $F_0(\zeta)=\sqrt r F$, $\zeta=\mathcal H(x_1)$ as in Section~3.1. Then $G_0=-r^{1/2}\partial_\zeta F_0/t+x_1^2F_0/(2tr^{5/2})$, so \eqref{eq:amplitude-bounds}, $r_0\asymp r$ and $tr^3\ge1$ give both estimates. For $x_1\ge1-\delta_t$, Lemmas~\ref{bs:kernel} and~\ref{lem:bv} give $|F|\ll t^{-1/3}$ on the transition (where $r_0\asymp t^{-1/3}$), $|F|\ll t^{-1/2}(x_1-1)^{-1/4}$ above it, and $|G_0|\ll t^{-2/3}\le t^{-1/2}r_0^{1/2}$.

For $i=2,3,4$, $\mathcal Lq(x_i)=q(x_i)-q(x_i)^{-1}$ gives $|\mathcal LS|\ll d^{-1/2}$ and $|\mathcal LH_0|\ll H_0/d$, since $|S|\gg\sqrt d$ and $|\mathcal L\omega|\ll1$. The definition of $b_\pm$ and \eqref{eq:amplitude-bounds} give $|\mathcal L b_{\sigma_i}(|x_i|)|\ll t^{-1}q(x_i)^{-5}\ll q(x_i)^{-2}$, using $tq(x_i)^3\ge1$. Thus $|a|+d|\mathcal La|\ll d^{-1/4}e^{-1/2}$ since $s^2\asymp d$, $p^2,R^2\asymp e$, and consequently
\[
 |P_0|+d|\mathcal LP_0|\ll d^{-3/4}e^{-1/2},
 \qquad
 |Q_0|+d|\mathcal LQ_0|\ll d^{-5/4}e^{-1/2}.
\]
Let $J'=J\cap\{|\omega|\le c_0d\}$ be nonempty, with endpoints $z_-,z_+$. Integrating the
differential identity, we obtain
\[
\begin{aligned}
 t^{-3/2}\int_{J'}Fa e^{i\Phi}\dd z
 &=t^{-5/2}
 \left[e^{i\Phi}(P_0F+Q_0G_0)\right]_{z_-}^{z_+}\\
 &\quad-t^{-5/2}\int_{J'}e^{i\Phi}
 (F\mathcal LP_0+G_0\mathcal LQ_0)\frac{\dd z}{z}.
\end{aligned}
\]
On $J'$, we have $d\asymp u/N$, $e\asymp v/N$
and $|\mathcal L\omega|\asymp1$. Consequently,
\[
 \int_{J'}r_0^{-1/2}\frac{\dd z}{z}\ll (u/N)^{3/4},
 \qquad
 \int_{J'}r_0^{1/2}\frac{\dd z}{z}\ll (u/N)^{5/4}.
\]
At endpoints introduced by the cuts, $r_0\asymp\sqrt d$, while at the endpoints of the
original interval $J$ it may be as small as $t^{-1/3}$. The terms from the interior and the
endpoints introduced by the cuts are $\ll t^{-3}(u/N)^{-1}(v/N)^{-1/2}\ll t^{-3}N^2/(uv)$. Together with the bound on $\omega\ge c_0d$, \eqref{eq:stripholder} and harmonic summation over $u,v$ give $\ll_*t^{-3}N^3$ before multiplication by $B$.

\emph{Boundary terms at the endpoints of $J$.}
It remains to sum over the original endpoints, each common to
all tuples. Put $\Lambda_m=|a_m|$ and
$f_n=r_0^{-1/2}=(|1-(nz/N)^2|+\delta_t)^{-1/4}$ for $n=n_1$.
On $|\omega|\le c_0d$, using $r_0\ll\sqrt d$ to bound the
$Q_0G_0$ term, we obtain
\[
 \begin{aligned}
 t^{-5/2}|P_0F+Q_0G_0|
 &\ll t^{-3}d^{-3/4}e^{-1/2}r_0^{-1/2}\\
 &\ll t^{-3}N^{5/4}u^{-3/4}v^{-1/2}f_n .
 \end{aligned}
\]
Extend this positive majorant to all admissible indices.
For fixed $n,u$, the two maps $v\mapsto n-v$ and
$v\mapsto|n-u-v|$ have multiplicities at most one and two.
H\"older, with exponents $4,4,2$ and $4,4/3$ respectively,
and the fourth-moment assumption give
\[
\begin{aligned}
 \sum_v
 \frac{\Lambda_{n-v}\Lambda_{|n-u-v|}}{\sqrt v}
 &\ll_*N^{1/2},\\
 \sum_{1\le u<n}\frac{\Lambda_{n-u}}{u^{3/4}}
 &\ll_*N^{1/4}.
\end{aligned}
\]
At most two integers satisfy $|n-N/z|<1$, where
$f_n\le t^{1/6}$. For the others
$f_n^{4/3}\le(N/|n-N/z|)^{1/3}$.
Thus $\sum_{n\le2N}f_n^{4/3}\ll N+t^{2/9}$, and H\"older gives
\[
\begin{aligned}
 &\sum_{n,u,v}
 \frac{f_n \Lambda_n \Lambda_{n-u}\Lambda_{n-v}\Lambda_{|n-u-v|}}
      {u^{3/4}v^{1/2}}\\
 &\qquad\ll_*N^{3/4}\sum_{n\le2N}f_n\Lambda_n
 \ll_*N(N+t^{2/9})^{3/4}.
\end{aligned}
\]
Multiply by $t^{-3}N^{5/4}$ for the two endpoints, using
$N^{5/4}N(N+t^{2/9})^{3/4}\le N^3+t^{1/6}N^{9/4}$.
The factor $t^{1/6}$ comes from the integers nearest the turning
point. Add the interior bound and multiply by $B$. For every
$J_y\subset[B,2B]$ this yields
\begin{equation}\label{eq:unpairedstrip}
 \left|\int_{J_y} R(f;y)\dd\lambda\right|
 \ll_* B(t^{-3}N^3+t^{-17/6}N^{9/4})
 \ll_* B^{-2}+t^{-7/12}B^{-5/4}.
\end{equation}
At $B\ge T^{1/2}$ the second term is $O(T^{-29/24})$.
The first determines the lower height in this proof, as
$B^{-2}$ exceeds $t^{-1}$ below $t^{1/2}$ by a fixed power.
Sum over $B=2^kY\le T$ and include the exponential tail to get,
for $T^{1/2}\le Y\le T$ and $Y<Z\le\infty$,
\begin{equation}\label{eq:unpairedtotal}
 \left|\int_Y^Z R(f;y)\dd\lambda\right|
 \ll_*Y^{-2}+t^{-7/12}Y^{-5/4}.
\end{equation}
The right side is $\ll_*T^{-1}$; adding the overlap proves
\eqref{eq:fbcomparison}.
\end{proof}

\emph{Why the bounded-variation estimate is needed.}
Take $N=6$, $(n_i)=(4,3,2,1)$ and $x_i=n_i z/N$, with $A=(rspR)^{-1/2}$. For signs $(-,+,+,+)$, $z^2\phi''/t=\sum_i\sigma_i/q(x_i)$ is positive at $z=1$ and tends to $-\infty$ as $z\to(3/2)^-$, so it changes sign on the oscillatory range for large $t$. For $(+,+,-,-)$, direct substitution gives $\phi',\phi''>0$ but $tW(5/4)<15/4<\min\{tW(1),tW(7/5)\}$, where $W=A/|\phi'|$.

\begin{proof}[Proof of Theorem~\ref{prop:strip}]
For the Maass form, take
$a_n=s_j^{1/2}(i\operatorname{sgn}n)^\ell\lambda_j(|n|)$
in Lemma~\ref{lem:fbstrip}. The fourth-moment assumption on $1\le L\le2t$ follows from
\eqref{eq:weights} and \eqref{eq:grs}, and polynomial growth from
\eqref{eq:weights} and $|\lambda_j(n)|\le2n$ in Section~2.2.
Hence \eqref{eq:fbcomparison} gives \eqref{eq:stripdet}.

\emph{Sharpness of \eqref{eq:stripdet} at prescribed area.}
Fix $0<\rho<1/2$. Take $J=[Y,Z)$ with $Y=t/(t^\rho+4)$ and $Z=t/4$. Then $m(Y,Z)=t^{-1+\rho}$ and eventually $Y\ge t^{1/2}$. Put $a=2\pi Y/t$, $w_n=|\lambda_j(n)|^4/n$. Write $c_k(y)$ for the Fourier coefficients in \eqref{eq:fourier}. For $n=1,2,4$, the substitution $x=2\pi ny/t$ gives
\[
 3\int_J\sum_{|k|=n}|c_k(y)|^4\dd\lambda
 =\frac{3s_j^2t w_n}{\pi}\int_{na}^{n\pi/2} B_t(tx)^4\dd x
 =\frac{3\pi s_j^2 w_n}{2t}\big(\log t+O(1)\big).
\]
Since $4a\le1/2$ for large $t$, \eqref{bs:leading} gives an integrated error $O(t^{-3}\delta_t^{-3/2})=O(t^{-2})$ up to $1-\delta_t$; above it use \eqref{eq:K4}. The constant term of $\sin^4$ is $3/8$, and $\int_{na}^{1-\delta_t}q^{-2}\dd x=\tfrac13\log t+O(1)$. For $k=2,4$, the oscillating terms satisfy
\[
 \left|\int_{na}^{1-\delta_t}e^{ikt\mathcal H(x)}\frac{\dd x}{q(x)^2}\right|
 \ll t^{-1}\left.\frac{x}{q(x)^3}\right|_{x=1-\delta_t}\ll1
\]
by integration by parts, since $x/q(x)^3$ increases.

The overlap correction $-3\sum_{n\ne0}|c_n(y)|^4$ in \eqref{eq:pair} is nonpositive. Put $h=\lambda_j(2)^2$. Since $\lambda_j(4)=h-1$ and $(h-1)^4\ge(h-1)^2-1/4$, we have $4(w_2+w_4)\ge 3(h-1/3)^2+5/12$. By \eqref{eq:unpairedtotal} and \eqref{eq:weights}, $t|\int_J R(u_j;y)\dd\lambda|/s_j^2\ll_* t^{-1+2\rho}+t^{-5/6+5\rho/4}=o(1)$. For fixed $\rho$, choose $C$ independent of $j$ so that each logarithmic factor for $n=1,2,4$ is at least $\log t-C>0$. The weighted sum of these factors is then at least $(w_1+w_2+w_4)(\log t-C)\ge(53/48)(\log t-C)$. Hence
\[
 \frac{t}{s_j^2}\left(3\int_J V_j^2\dd\lambda-I_j(Y,Z)\right)
 \ge \frac{53\pi}{32}\log t-O(1).
\]
Since $s_j^2=t^{o(1)}$, this proves sharpness of
\eqref{eq:stripdet} at area $t^{-1+\rho}$,
not optimality of the relative error in
Corollary~\ref{cor:strip}.
\end{proof}

When the spacing $1/N$ is comparable to $\delta_t$, the phase derivative of the three remaining oscillating factors can vanish. Take $(m+1,-m,-m,m-1)$ with $m=\lfloor t^{2/3}/6\rfloor$, $\alpha=z/N$, and $s=p=q(m\alpha)$, $R=q((m-1)\alpha)$. For signs $(+,+,-)$ the logarithmic phase derivative is $-t(2s-R)$, and
\[
 (2s-R)(2s+R)=3-(3m^2+2m-1)\alpha^2.
\]
Set $\alpha_*=\sqrt{3/(3m^2+2m-1)}$ and $B=t\alpha_*/(3\pi)$, so $\alpha=\alpha_*$ at $z_0=3/2$. Since $m\alpha_*=1-1/(3m)+O(m^{-2})$, $x_1-1\sim4\delta_t$ and $1-x_2=1-x_3\sim2\delta_t$, yet $2s-R=0$ and $\omega/d\to-4/3$. At $B\asymp t^{1/3}$ the
decay bound on $\omega<-c_0d$ does not give a negligible contribution, and the
nonvanishing-derivative hypothesis of \eqref{eq:bvtest} fails for the remaining three
factors. Thus the separated-turning-point argument does not extend unchanged to $B\asymp t^{1/3}$. Neither this example nor \eqref{eq:unpairedstrip} establishes optimality of the lower height in Theorem~\ref{prop:strip}.

\section{Horizontal second moments and moving endpoints}\label{hv:section}
For even forms and fixed $y$, Ghosh, Reznikov and Sarnak \cite[Theorem~1.1]{GRS} obtained $t_j^{-\epsilon}\ll_{\epsilon,y}V_j(y)\ll_{\epsilon,y}t_j^\epsilon$ and recorded the conjecture $V_j(y)\to c_X$ \cite[Remark~1.2]{GRS}. We estimate $V_j-c_X$ in mean square on moving height intervals.

\begin{theorem}\label{hv:main}
Let $1\le G\le T/10$ and $y_0\le B\le T/(20\pi)$. Then
\begin{equation}\label{hv:slab}
 \av B\int_B^{2B}|V_j(y)-c_X|^2\dd\lambda
 \ll_* T^{-2/3}+\frac1{\sqrt T\,G}+B/T .
\end{equation}
For $4T^{-2/3}\le\nu\le1/16$ independent of $j$, we also have
\[
 \av B\int_B^{2B}\!\left(|V_j-c_X|^2+|V(P_{\nu,\nu};y)-c_X|^2\right)\dd\lambda
 \ll_* \nu+\frac1{\sqrt T\,G}+B/T .
\]
In particular,
\begin{equation}\label{hv:bound}
 \av\int_0^\infty(V_j-c_X)^2\dd\omega\ll_* \frac1{\sqrt T\,G}+T^{-2/3}.
\end{equation}
\end{theorem}
We prove the theorem by approximating $V_j(y)$ by a height-independent constant.

\subsection{Approximation on one interval}

For $y_0/4\le B\le T/(20\pi)$ put
\[
 \|H\|_B^2=B\int_B^{2B}|H(y)|^2\dd\lambda,\quad
 R=\frac{T}{4\pi B},\quad N=\frac{t}{2\pi y},\quad z=\frac NR.
\]
Then
\begin{equation}\label{eq:height-change}
\begin{gathered}
 N\in[(t/T)R,2(t/T)R]\subset[R,3R],\\
 B\dd\lambda=\frac{T}{2t}|\dd z|
 =\frac{T}{2t}\frac{|\dd N|}{R}.
\end{gathered}
\end{equation}
For $\delta_t\le m_0\le b_0\le1/4$ we prove
\begin{equation}\label{hv:width}
 \left\|\sup_{\substack{\delta_t\le m\le b\le b_0\\m\le m_0}}|V_j-V(P_{b,m};\cdot)|\right\|_B^2
 \ll_* m_0+b_0^2+B/T .
\end{equation}
The supremum is measurable by continuity in the widths.
With $x_n=n/N$, Parseval in \eqref{eq:fourier} gives
\[
 \begin{gathered}
 V_j(y)=\frac{s_j}{N}\sum_{n\ge1}\lambda_j(n)^2\mathcal K_t(x_n),
 \qquad \mathcal K_t(x)=\frac{t}{\pi}|B_t(tx)|^2,\\
 \mathcal L_t(x)=\frac{1+\sin(2t\mathcal H(x))}{q(x)}
 \qquad(0<x\le1-\delta_t).
 \end{gathered}
\]
Here the two Fourier signs give $2y=t/(\pi N)$, and
$\mathcal L_t$ is the kernel after replacing $B_t$ by $W_t$.
For $P_{b,m}$ the kernel is $\mathcal L_t\chi_{b,m}^2$ on
$[b,1-m]$ and zero elsewhere. For $x\le1/2$ both kernels are
bounded, with difference $O(t^{-1})$ by Lemma~\ref{bs:kernel}.
By \eqref{eq:grs} and Cauchy--Schwarz, the contributions to the
second-moment difference from $x\le2b_0$ and $2b_0<x\le1/2$
are pointwise $O_*(b_0)$ and $O_*(t^{-1})$, respectively,
uniformly in the widths. Since $B\int_B^{2B}\dd\lambda=1/2$,
their contribution to the squared norm is $O_*(b_0^2+t^{-2})$.

On a band $I$ of length $O(\delta)$ in $[1/2,2]$, suppose that
the absolute kernel error is at most $E$ for all the widths.
Then
\begin{equation}\label{hv:count}
 \int_1^3\left(\frac{E}{R}\sum_{n/(Rz)\in I}|\lambda_j(n)|^2\right)^2\dd z
 \ll_* E^2\delta(\delta+R^{-1}).
\end{equation}
Indeed, there are $O(1+\delta R)$ indices at fixed $z$, and for each $n\asymp R$ the
admissible $z$-interval has length $O(\delta)$; Cauchy--Schwarz
and \eqref{eq:grs} give the estimate.
For $|x-1|\le\delta_t$ the cutoff vanishes; use
$\delta=\delta_t$, $E\ll\delta_t^{-1/2}$. For $1/2\le x<1$ with
$\delta\le1-x\le2\delta$, $\delta\ge\delta_t$, the estimates
after Lemma~\ref{bs:kernel} give
\[
 |\mathcal K_t|+|\mathcal L_t|\ll\delta^{-1/2},\qquad
 |\mathcal K_t-\mathcal L_t|\ll t^{-1}\delta^{-2}.
\]
Use the first bound for $\delta\le2m_0$; otherwise the cutoff
is one, since $x\ge2b$ and $1-x>2m$, and \eqref{hv:count} gives
\[
 E^2\delta(\delta+R^{-1})
 \ll(t^2\delta^3)^{-1}(\delta+R^{-1})\ll\delta_t+R^{-1}.
\]
Above the transition up to $x=2$ use
$E\ll\delta^{-1/2}e^{-ct\delta^{3/2}}$ for the same bound;
beyond $x=2$ use \eqref{eq:far-tail} and $|\lambda_j(n)|\le2n$.
All these majorants are uniform in the widths. Sum the dyadic
band norms to prove \eqref{hv:width}.

For $V_j$ use the sharp upper cutoff at $1-\nu_0$ with
$\nu_0=4T^{-2/3}$ independent of $j$. Set
\[
 (A_j(N),Z_j(N))=\frac{s_j}{N}
 \sum_{0<n\le(1-\nu_0)N}\frac{\lambda_j(n)^2}{q(n/N)}
 \big(1,e^{2it\mathcal H(n/N)}\big).
\]
Evaluate both sums at $N=t/(2\pi y)$. Then $A_j+\Im Z_j$ is the horizontal
second moment of the sharp-cutoff polynomial of
Proposition~\ref{bs:cut}, with $m=\nu_0$. The same majorants
and \eqref{hv:count}, now without a lower cutoff, give
$\|V_j-A_j-\Im Z_j\|_B^2\ll_*\nu_0+R^{-1}$.
We claim
\begin{equation}\label{hv:osc}
 \|Z_j\|_B^2+\|V_j-A_j\|_B^2\ll_* T^{-2/3}+B/T .
\end{equation}

Split the sum for $Z_j$ before squaring. Use the bands $\delta\le1-x\le2\delta$ for $x>1/2$, starting at $\nu_0$, and assign $\delta=1$ to $0<x\le1/2$. In each band the diagonal is $\ll_* R^{-1}$ by \eqref{eq:grs}, since the squared weight is $O(1/(R^2\delta))$ apart from $s_j^2$ and each index occurs for length $O(\delta)$ in $z$.

For $n\ne m$ put
$q_n=q(n/(Rz))$, $q_m=q(m/(Rz))$ and
\[
 \Phi=2t(\mathcal H(n/(Rz))-\mathcal H(m/(Rz))).
\] On the common interval $\Phi'=2t(q_n-q_m)/z$ has fixed nonzero sign. Dividing the product of the weights by $|\Phi'|$ gives the exact formula
\begin{equation}\label{eq:osc-ratio}
 \frac{1}{R^2z^2 q_n q_m|\Phi'|}
 =\frac{z}{2t|n^2-m^2|}\left(\frac1{q_n}+\frac1{q_m}\right).
\end{equation}
The right side of \eqref{eq:osc-ratio} has supremum and total variation $O((t|n^2-m^2|\sqrt\delta)^{-1})$, since the reciprocal roots decrease and $1\le z\le3$. Integration by parts including endpoints gives
\[
 \ll_*\frac{1}{t\sqrt\delta}
 \sum_{\substack{n,m\le3R\\n\ne m}}\frac{|\lambda_j(n)\lambda_j(m)|^2}{|n^2-m^2|}
 \ll_*\frac1{t\sqrt\delta},
\]
using $2ab\le a^2+b^2$, \eqref{eq:grs} and $\sum_{m\ne n,m\le3R}|n^2-m^2|^{-1}\ll\log(2R)/n$. Since $1/(t\sqrt{\nu_0})\ll T^{-2/3}$, summing
the norms, we obtain \eqref{hv:osc}.

\subsection{Approximation by a constant}
Let $a=1-\nu_0$, $I_a=\int_0^a q(x)^{-1}\dd x=\arcsin a$.
Fix $L=\lceil8T\log T\rceil$ for the whole window, so
$3R\le L$ even at $B=y_0/4$.
The identity $\lambda_j(n)^2=\sum_{l\mid n}\lambda_j(l^2)$ gives
\[
 A_j(N)=s_j\sum_{l\le L}\lambda_j(l^2)r_l(N),\quad
 r_l(N)=\frac1N\sum_{1\le k\le aN/l}q(kl/N)^{-1}.
\]
Replace every coefficient by $I_a/l$, including for an empty
sum. We claim
\begin{equation}\label{hv:compare}
 \begin{aligned}
 C_j^\circ&=s_j I_a\sum_{l\le L}\frac{\lambda_j(l^2)}l,\\
 \av\|V_j-C_j^\circ\|_B^2&\ll_* T^{-2/3}+\frac1{\sqrt T\,G}+B/T .
 \end{aligned}
\end{equation}
Here $C_j^\circ$ is independent of $B$. To prove the estimate
we first show, for every positive integer $l$,
\begin{equation}\label{hv:mesh}
 \frac1R\int_R^{3R}\left|r_l(N)-\frac{I_a}{l}\right|^2\dd N
 \ll_* \min\left(\frac1{Rl},\frac1{l^2}\right).
\end{equation}
For $l>3R$, $r_l=0$. Otherwise put $M=N/l$ and
$p=\lfloor aM\rfloor$. By monotonicity the right-endpoint
Riemann-sum error on $[0,p/M]$, multiplied by $M$, lies in
$[0,q(p/M)^{-1}-1]$. Also $a-p/M<1/M$ gives
$M\int_{p/M}^a q(x)^{-1}\dd x\le2\sqrt M$, since
$q(x)^{-1}\le(1-x)^{-1/2}$. Thus
\[
 E(M):=\sum_{k=1}^p q(k/M)^{-1}-MI_a,\quad
 |E(M)|\le{\bf1}_{p\ge1}q(p/M)^{-1}+2\sqrt M.
\]
On $p/a\le M<(p+1)/a$, $p\ge1$,
$q(p/M)^{-2}\le1+p/(M-p)$, so
\[
 \int_{p/a}^{(p+1)/a}q(p/M)^{-2}\dd M
 \le a^{-1}+p\log\left(1+\frac1{p\nu_0}\right).
\]
Sum over $p\le3R/l$, including $p=0$ by the remainder bound:
\[
 \int_{R/l}^{3R/l}|E(M)|^2\dd M
 \ll(R/l)^2\log(2/\nu_0).
\]
Since $r_l(N)-I_a/l=E(N/l)/N$, the left side of
\eqref{hv:mesh} is $O_*(lR^{-3}(R/l)^2)=O_*(1/(Rl))$,
which is $O_*(l^{-2})$ when $R<l\le3R$.

By \eqref{eq:height-change}, enlarge the integral of
$|A_j-C_j^\circ|^2$ to $[R,3R]$ with measure $\dd N/R$
(up to an absolute factor) and sum over $j$ at fixed $N$.
The vector $b_l=r_l(N)-I_a/l$ for $l\le L$, zero otherwise,
is independent of $j$. On $K\le l<2K$, apply
\cite[(1.5), (1.9), Theorem~1.2]{Young} with Young's parameters
$(\Delta,N)=(G,K)$ and restrict the window and parity by
positivity. The harmonic-weight bound has factor
$O_*(TG+\sqrt T K)$ for $K\le T$ and
$O_*(GK+K^{3/2})=O_*(TG+\sqrt T K)$ for
$T<K\le L\ll T\log T$, $L<T^2$.
Using \eqref{eq:weights} and dividing by $TG$, we obtain
\begin{equation}\label{hv:vector}
 \av\left|s_j\sum_{K\le l<2K}b_l\lambda_j(l^2)\right|^2
 \ll_* \left(1+\frac{K}{\sqrt T\,G}\right)\sum_{K\le l<2K}|b_l|^2 .
\end{equation}
Cauchy--Schwarz over dyadic $K$, integration in $\dd N/R$
and \eqref{hv:mesh} give
\[
 \av\|A_j-C_j^\circ\|_B^2
 \ll_*\sum_{l\le L}\left(1+\frac l{\sqrt T\,G}\right)
 \min\left(\frac1{Rl},\frac1{l^2}\right)
 \ll_* R^{-1}+\frac1{\sqrt T\,G}.
\]
Together with \eqref{hv:osc} this proves \eqref{hv:compare}.
Applying \eqref{hv:vector} to $I_a/l$, we also obtain
$\av|C_j^\circ|^2\ll_*1$.

To normalize $C_j^\circ$ without evaluating the Hecke sum,
put $I=[y_0,T/100]$. By $V_j^2\le U_j$ and \eqref{bs:cusp},
\begin{equation}\label{eq:Vtail}
 \int_{T/100}^\infty(1+V_j^2)\dd\lambda\ll_* T^{-1}.
\end{equation}
Thus \eqref{eq:bottom} with $B=8$, \eqref{eq:globalL4} and
\eqref{eq:Vtail} give
$\int_{I^c}(1+V_j^2)\dd\omega\ll_*T^{-1}$ for each form.
Since $\av|C_j^\circ|^2\ll_*1$, also
$\av\int_{I^c}|V_j-C_j^\circ|^2\dd\omega\ll_*T^{-1}$.
Cover $I$ by $[B,2B]$, $B=2^ky_0\le T/100$, $k\ge0$.
As $w\le1$, \eqref{hv:compare} gives
\[
 \av\int |V_j-C_j^\circ|^2\dd\omega
 \ll_* T^{-1}+\sum_B\left(\frac{T^{-2/3}+1/(\sqrt T\,G)}B+\frac1T\right)
 \ll_* T^{-2/3}+\frac1{\sqrt T\,G}.
\]
By \eqref{eq:unfold}, $\int(V_j-c_X)\dd\omega=0$, so
\begin{equation}\label{eq:projection}
 \int |V_j-C_j^\circ|^2\dd\omega
 =\int |V_j-c_X|^2\dd\omega+v_X|C_j^\circ-c_X|^2 .
\end{equation}
The first term proves \eqref{hv:bound}; the second, together
with \eqref{hv:compare} and $B\int_B^{2B}\dd\lambda=1/2$,
gives \eqref{hv:slab} by the triangle inequality.
For $P_{\nu,\nu}$ use \eqref{hv:width} with $m_0=b_0=\nu$
and $\av1\ll_*1$.
\hfill$\square$

\emph{Necessity of the counting term and height integration.}
The relations $\lambda_j(9)=\lambda_j(3)^2-1$, $\lambda_j(27)=\lambda_j(3)(\lambda_j(3)^2-2)$ imply $\max(|\lambda_j(9)|,|\lambda_j(27)|)\ge1/3$. For such an index $n$, take $R=2n/3$, $I=[1-\delta,1]$, $\delta=\delta_t$ in \eqref{hv:count}. The
index lies in the band for $3/2\le z\le3/(2(1-\delta))$, so the left side is $\gg E^2\delta$; the counting term $R^{-1}$ cannot be omitted.

For a pointwise version of \eqref{hv:mesh}, take $T=k^3$, $l=1$, $N=k/a$, $R=2N/3$. The last summand $q(a)^{-1}/N\to1/\sqrt8$, whereas monotonicity bounds the error through $(k-1)/N$ by $q((k-1)/N)^{-1}/N=O(k^{-1/2})$, and the remaining integral up to $a$ is $O(k^{-1/2})$. Thus $r_1(N)-I_a$ need not tend to zero.

\subsection{Moving endpoints}
\begin{proof}[Proof of Theorem~\ref{th:strip}]
Put $H=T^{1/2}$. Sum \eqref{hv:slab} divided by $B$ over $B=2^kH\le T/100$, $k\ge0$ (these $B$ lie in the range of the theorem). Each term is $O_*(T^{-2/3}/B+1/(\sqrt T GB)+1/T)=O_*(T^{-1})$. For
the remaining tail, use \eqref{eq:Vtail} and $\av1\ll_*1$. We obtain
\begin{equation}\label{eq:stripvar}
 \av\int_H^\infty |V_j-c_X|^2\dd\lambda\ll_* T^{-1}.
\end{equation}
On $J=[Y,Z)$ insert $\sqrt3\|V_j\|_{L^2(J,\dd\lambda)}$ between $\sqrt{I_j}$ and $\sqrt3\|c_X\|_{L^2(J,\dd\lambda)}$. By $|\sqrt a-\sqrt b|^2\le |a-b|$ for $a,b\ge0$ and the reverse triangle inequality,
\[
 \left|\sqrt{I_j(Y,Z)}-\sqrt{c_4m(Y,Z)}\right|^2
 \le 2\left|I_j(Y,Z)-3\int_J V_j^2\dd\lambda\right|
       +6\int_H^\infty|V_j-c_X|^2\dd\lambda .
\]
By \eqref{eq:stripdet} the first term is $\ll_*T^{-1}$ uniformly in $J$. The second is independent of $J$. Take the supremum for each form, then average using $\av1\ll_*1$ and \eqref{eq:stripvar}.
\end{proof}

\begin{proof}[Proof of Corollary~\ref{cor:strip}]
Let $W_j=\sup_{Y,Z}|\sqrt{I_j(Y,Z)/(c_4m(Y,Z))}-1|$ over the strips of the corollary. By \eqref{eq:stripmax}, $\av W_j^2\ll_{a,\epsilon}T^{-\rho+\epsilon}$ since $c_4m\ge ac_4T^{-1+\rho}$. The relative error is at most $2W_j+W_j^2$, giving the first claim by Cauchy--Schwarz and $\av1\ll_*1$. Since $W_j\le T^{-\beta}/3$ implies $2W_j+W_j^2<T^{-\beta}$, apply
Markov's inequality to $W_j^2$ at $T^{-2\beta}/9$ and, when $G\ge(\log T)^2$, divide by the number $\asymp TG$ of forms in \eqref{eq:counting}.
\end{proof}

\subsection{A uniform bound for the cusp integrals}
Put $p(y)=T^{-1/4}G^{-1/2}+T^{-1/3}+\sqrt{y/T}$ and
\[
 J_j=\int_1^\infty \frac{|V_j(y)^2-c_X^2|}{p(y)}\frac{\dd y}{y}.
\]
By \eqref{hv:slab}, for $1\le B<T/100$,
$\av B\int_B^{2B}|V_j-c_X|^2\dd\lambda\ll_*p(B)^2$.
Since $p(y)\asymp p(B)$ on $[B,2B]$, Cauchy--Schwarz bounds the square of the contribution
of $[B,2B]$ to $J_j$ by a constant times
\[
 \frac{B\int_B^{2B}|V_j-c_X|^2\dd\lambda}{p(B)^2}
 \cdot B\int_B^{2B}(V_j+c_X)^2\dd\lambda.
\]
The second factor is $\ll_*1$ by \eqref{bs:cusp} and
$V_j^2\le U_j$. On the upper tail $p(y)\ge\sqrt{y/T}$,
so the constant term has bounded integral and
$y/p(y)\le T$ for $y\le T$. By \eqref{eq:Vtail} and exponential
decay \eqref{eq:far-tail} above $T$,
$\int_{T/100}^\infty |V_j^2-c_X^2|p(y)^{-1}\dd y/y\ll_*1$.
Apply the triangle inequality in the normalized spectral $L^2$ norm to sum over dyadic
intervals and the tail, using \eqref{hv:slab} and $\av1\ll_*1$.
Since $p(y)/y$ decreases, $Yp(y)/y\le p(Y)$ for $y\ge Y\ge1$.
This gives the following bounds for both sharp and smoothed
cusp integrals:
\begin{equation}\label{eq:cusp-variance}
\begin{gathered}
 \av J_j^2\ll_*1,\\
 Y\int_Y^\infty|V_j^2-c_X^2|\dd\lambda\le p(Y)J_j
 \qquad(1\le Y\le T).
\end{gathered}
\end{equation}

\section{Off-diagonal estimates in spectral windows}\label{sec:scale}
For $Y>0$ and $\psi$ continuous and compactly supported on
$(0,\infty)$, put
$R_{\psi,Y}(P)=\int_0^\infty\psi(y/Y)R(P;y)\dd\lambda$.
The overlap in \eqref{eq:pair} is controlled by
\eqref{bs:overlap}; we estimate the unpaired terms in spectral
mean, uniformly for tests with derivatives growing with $T$.
For $0<\gamma<1/200$, set
$\mu=T^{-2/3+\gamma}$, $\xi=\sqrt\mu$ and $P_j^*=P_{\xi,\mu}$.
For large $T$, $\delta_t\le\mu\le\xi\le1/4$; in
\eqref{bs:cutoff}, $m+b^2=2\mu$ and $\sqrt m+b=2\xi$.
\Needspace{11\baselineskip}
\begin{proposition}\label{prop:scale}
Fix $L>0$, an interval $J=[\alpha,\beta]\subset(0,\infty)$ and $0\le\theta\le1/12$. Set $k=\lceil 8/\gamma\rceil$ and let $\mathcal D_\theta(J)$ consist of the functions $\psi\in C_c^k(J^\circ)$ with $\|\psi^{(i)}\|_\infty\le T^{i\theta}$ for $0\le i\le k$. For $(L\log T)^{-1}\le Y\le T^{1/3}$ put $M_Y=\max(1,Y)$. If $0<\eta<1/2$ and $T^{1/2+\eta}\le G\le T/10$, then
\begin{align}
 \av\sup_{\psi\in\mathcal D_\theta(J)}|R_{\psi,Y}(P_j^*)|
 &\ll_{J,L,\gamma,\epsilon}
 \frac{T^\epsilon(1+Y^{-2})}{M_Y}
 \left(T^{-\eta+(\theta+\gamma)/2}+T^{-1/9}\right).
 \label{qt:scale}
\end{align}

\end{proposition}
The first term saves a power when $\theta+\gamma<2\eta$. Since the window contains finitely many forms, it suffices to bound $\av|R_{\psi_j,Y}(P_j^*)|$ uniformly for arbitrary choices $\psi_j\in\mathcal D_\theta(J)$, approximating each supremum.
\subsection{Separating the ranges of summation}

Expand $P_j^*$ over the unpaired tuples of Section~2.4.
Write the Fourier indices as $\varepsilon_i n_i$, $n_i>0$,
$\sum_i\varepsilon_i n_i=0$, and use $\sigma_i$ for the signs
in the sine expansion. Constants depend only on signs and
parity, and the four $\sqrt y$ factors cancel $y^{-2}$.
Put $N_0=T/Y$. On the test support
$n_i\le N=\lfloor11N_0/(20\pi\alpha)\rfloor$, since
$y\ge\alpha Y$, $t_j\le11T/10$ and $2\pi n_i y/t_j\le1$.

Suppose each sign vector has two plus signs. Order so that
$\varepsilon_1=\varepsilon_2=1$, $\varepsilon_3=\varepsilon_4=-1$.
With $u=n_4$, $v=n_2$, $h=n_1-n_4$, $a=u-v$, the absolute
tuple is $(u+h,v,v+h,u)$ and $ah\ne0$ (the excluded cases
are paired). Put $c=2\pi y/t$ and
$\omega_n=\mathcal H(c(n+h))-\mathcal H(cn)$ on the support
of the two cutoffs. Reverse all $\sigma_i$ if necessary to
take $\sigma_1=1$. The other plus sign at position $2$ or $3$
gives respectively $\phi_-=t(\omega_u-\omega_v)$ or
$\phi_+=t(\omega_u+\omega_v)$. Position $4$ reduces to the
second case by exchanging positions $3,4$.
For $\phi_-$ the same exchange preserves the phase and sends
$(u,v,h,a)$ to $(v+h,v,a,h)$. Keep $|h|\le|a|$ in the original
sum and exchange $|h|>|a|$, so the exchanged sum has
$|h|<|a|$. For $\phi_+$ keep the signed shift $h$.

Put $H_*=T^{4/9}/M_Y$ and $D_*=T^{1+\theta+\gamma}/M_Y^2$.
Section~6.2 treats the ranges
\[
\begin{array}{ll}
 \phi_+:&0<|h|\le H_*,\\
 \phi_-:&0<|h|\le H_*\ \text{or}\ (|h|>H_*,\ |ah|\le D_*).
\end{array}
\]
In either range $h^2\le D_*$: for shorter shifts
$H_*^2\le D_*$, and for longer shifts
$h^2\le|ah|\le D_*$ by the exchange. All restrictions are
independent of $j$. Section~\ref{sec:ibp} treats the other
unpaired terms. To balance the bounds in the two arguments, we choose thresholds satisfying
\[
 \frac{M_YH_*^2}{N_0},\ \frac1{H_*Y\xi}\ll_L T^{-1/9}\log T,
 \qquad
 \frac{Y^2D_*}{T}\gg_L\frac{T^{\theta+\gamma}}{(\log T)^2}.
\]
The last inequality ensures that the lower bound for the phase derivative is sufficient to
control the derivatives of the test function.

\subsection{Shifted convolution sums of Hecke eigenvalues}

Sun and Zhang \cite[\S5, Lemma~5.1]{SZ} separate the spectral parameter by Fourier series in a restriction problem on a vertical geodesic. We partition the spectral interval according to the spread of the frequencies.

\Needspace{10\baselineskip}
\begin{lemma}\label{lem:fixed}
Let $h\ne0$ be an integer and $1\le K\ll_{J,L}T\log T$. On any nonempty set of integers satisfying $1\le n,n+h\le4K$, take $b_n\in\C$ and $\Omega_n\in\R$ independent of $j$. Put $\Delta=\max_n\Omega_n-\min_n\Omega_n$.
If $G^{-1}+\Delta\le1$, then
\[
 \av\left|\frac{s_j}{T}\sum_n b_n\lambda_j(n)\lambda_j(n+h)e^{it_j\Omega_n}\right|^2
 \ll_*\frac{TG+K^2(1+G\Delta)}{T^3G}\sum_n |b_n|^2 .
\]
\end{lemma}
\begin{proof}
Start with arbitrary fixed coefficients $a_n$ supported on the given set. The Hecke relation gives
\[
 \begin{aligned}
 \sum_n a_n\lambda_j(n)\lambda_j(n+h)&=\sum_{m\le16K^2}c_m\lambda_j(m),\\
 c_m&=\sum_{d\mid |h|}\ \sum_{\substack{d\mid n\\n(n+h)=md^2}} a_n .
 \end{aligned}
\]
For each $d\mid|h|$, the index map $n\mapsto n(n+h)/d^2$ is injective on admissible multiples of $d$ since $2n+h>0$. Since $|h|\le4K$, the
triangle inequality gives $\|c\|_2\le d(|h|)\|a\|_2\ll_*\|a\|_2$, including overlaps between divisors.

To remove the common phase, put $v_n=\Omega_n-\min_m\Omega_m$. Partition $(T,T+G]$ into $P=\lfloor1+G\Delta\rfloor$ intervals $I=(B,B+D]$ of length $D=G/P$. The hypothesis gives $1\le D\le B$ and $D\Delta\le1$. For $S_j(u)=\sum_n b_ne^{iuv_n}\lambda_j(n)\lambda_j(n+h)$ and $t_j\in I$, integration and Cauchy--Schwarz give
\begin{equation}\label{eq:fixed-phase}
 |S_j(t_j)|^2\le 2|S_j(B)|^2+
       2D\int_B^{B+D}|S_j'(u)|^2\dd u .
\end{equation}
At the fixed endpoints and each fixed $u$, apply the preceding norm bound and \eqref{eq:local-sieve} with $Q=16K^2$ to the vectors $(b_ne^{iBv_n})$ and $(iv_nb_ne^{iuv_n})$, independent of $j$. Since $0\le v_n\le\Delta$,
\[
 \sum_{t_j\in I}s_j^2|S_j(t_j)|^2\ll_*(TD+K^2)(1+D^2\Delta^2)\sum_n|b_n|^2.
\]
Sum over $I$ and divide by $T^3G$.
\end{proof}

Set $y=Y(t_j/T)z$ and extend $\psi_j$ by zero.
Its rescaled support lies in $J_*=[10\alpha/11,\beta]$.
Put $c=2\pi z/N_0$ and
\[
 f_n=\chi_{\xi,\mu}(cn)q(cn)^{-1/2}
 \quad(\xi\le cn\le1-\mu),
\]
zero otherwise. Since $2\pi ny/t_j=cn$, the factors
$f_nf_{n+h}$, their support and the frequencies $\omega_n$
are independent of $j$ for fixed $z,h$. Put
\[
 a_n=\frac{s_j}{T}f_nf_{n+h}
 \lambda_j(n)\lambda_j(n+h)e^{it_j\omega_n}
\]
on $1\le n,n+h\le N$, $f_nf_{n+h}\ne0$, and zero otherwise.
Use $S=N$ for $0<|h|\le H_*$ and, for the longer shifts
(which occur only for $\phi_-$), $S=\min(N,\lfloor D_*/|h|\rfloor)$.
Let $E$ consist of the integers $a=u-v$ with
$|a|\le\min(S,N-1)$ and
\[
 |a|\ge
 \begin{cases}
  1 & \text{for }\phi_+,\\
  |h| & \text{for the original }\phi_-\text{ sum},\\
  |h|+1 & \text{for the exchanged }\phi_-\text{ sum}.
 \end{cases}
\]
Since $t_j^{-2}\dd y=T^{-2}Y(T/t_j)\dd z$, the contribution
for fixed $h$ is, up to a constant,
\[
 Y\int_{J_*}(T/t_j)\psi_j(t_jz/T)
 \begin{cases}
 \displaystyle\sum_{u-v\in E}a_u\overline{a_v},
       &\phi_-,\\
 \displaystyle\sum_{u-v\in E}a_ua_v,
       &\phi_+
 \end{cases}
 \dd z.
\]
Reversing all phase signs conjugates the sum. Before taking
the spectral mean, bound the outer factor
$(T/t_j)\psi_j(t_jz/T)$ by one.

To apply Lemma~\ref{lem:fixed}, separate the restriction $u-v\in E$
by Fourier inversion and control the spread of $\omega_n$ by
working on blocks. For nonempty $E$, split $[1,N]\cap\Z$
into blocks of length $S$
(possibly shorter at the end). Only equal or adjacent blocks,
denoted $I\sim I'$, contribute. For $u\in I,v\in I'$, $d\in E$,
$|u-v-d|\le3S-1<4S$; thus congruence modulo $M=4S$ implies
equality. Define
\[
 \widehat{\mathbf1_E}(l)=\frac1M\sum_{d\in E}e(-ld/M),\quad
 A_I(l)=\sum_{n\in I}a_ne(ln/M).
\]
Fourier inversion gives
\[
 \sum_{u-v\in E}a_u\overline{a_v}
 =\sum_{l\bmod M}\widehat{\mathbf1_E}(l)
 \sum_{I\sim I'}A_I(l)\overline{A_{I'}(l)}.
\]
For $a_ua_v$ use $A_{I'}(-l)$ in place of the conjugate.
Each block has at most three partners, and
$|\widehat{\mathbf1_E}(-l)|=|\widehat{\mathbf1_E}(l)|$;
hence $2|AB|\le|A|^2+|B|^2$ gives
\begin{equation}\label{eq:rectangles}
\begin{aligned}
 &\max\left\{
 \left|\sum_{u-v\in E}a_u\overline{a_v}\right|,
 \left|\sum_{u-v\in E}a_u a_v\right|
 \right\}\\
 &\qquad\le 3\sum_{l\bmod M}|\widehat{\mathbf1_E}(l)|
 \sum_I|A_I(l)|^2.
\end{aligned}
\end{equation}
Since $E$ is a union of at most two integer intervals,
$\sum_{l\bmod M}|\widehat{\mathbf1_E}(l)|\ll\log(2S)$ by
the geometric sum.

Split $A_I(l)$ into dyadic ranges $K\le\min(n,n+h)<2K$;
apply Cauchy--Schwarz over $K$. At fixed $z,h,I,K,l$ use
$b_n=f_nf_{n+h}e(ln/M)$, $\Omega_n=\omega_n$ on the
dyadic block support with $1\le n,n+h\le N$ and
$f_nf_{n+h}\ne0$ ($b_n=0$ otherwise). Both are independent of $j$. On nonempty supports
$\xi N_0\ll_J K\ll_J N_0$ and
\[
 \frac{|h|}{\xi N_0}\le\frac{\sqrt{D_*}}{\xi N_0}
 =\frac{Y}{M_Y}T^{-1/6+\theta/2}\le T^{-1/8}.
\]
Thus $n,n+h\le4K$ for large $T$.
Integrating $\mathcal H'(x)=-q(x)/x$ between $cn$ and $c(n+h)$, we obtain $|\omega_n|\le|h|/K$.
For the actual spread $\Delta$ on each nonempty support,
\[
 G^{-1}+\Delta\le T^{-1/2-\eta}+2|h|/K\ll_J T^{-1/8}<1
\]
for sufficiently large $T$. Lemma~\ref{lem:fixed} applies:
the partition may depend on $z,h,I,K$ but not on $j$.

For longer shifts and $n,n'$ in the same support, put $x=c(n+w)$, $x'=c(n'+w)$ for $w$ between $0$ and $h$, so $x,x'\in[\xi,1-\mu]$, $b=|x-x'|<cS$. Using
\[
 \omega_n-\omega_{n'}=c\int_0^h(\mathcal H'(x)-\mathcal H'(x'))\dd w,
 \qquad \mathcal H'(x)=-\frac1x+\frac{x}{1+q(x)},
\]
the two terms vary by at most $b/(xx')$ and $b+\sqrt{2b}$, since $|q(x)-q(x')|\le\sqrt{2b}$. As $x,x'\gg_J K/N_0$,
\[
 |\omega_n-\omega_{n'}|\ll_J\frac{|h|S}{K^2}
 +\frac{|h|}{N_0}\sqrt{\frac S{N_0}},
\]
without a power of $\mu^{-1}$.
In the conclusion of Lemma~\ref{lem:fixed} use the upper bound $\Delta\le\Delta_K$, where
\[
 \Delta_K=
 \begin{cases}
  2|h|/K,& |h|\le H_*,\\
  C_J\left(
  |h|S/K^2+(|h|/N_0)\sqrt{S/N_0}
  \right),& |h|>H_*,
 \end{cases}
\]
with a suitable constant $C_J$.

For fixed $h,K,l$, the blocks $I$ are disjoint.
Since $2|f_nf_{n+h}|^2\le|f_n|^4+|f_{n+h}|^4$,
the sum over the blocks of the integrated squared coefficient norms is at most
\[
 \sum_{\substack{n\\1\le n,n+h\le4K}}
 \int_{J_*}|f_nf_{n+h}|^2\dd z
 \le\sum_{n\le4K}\int_{J_*}|f_n|^4\dd z
 \ll_J K\log T .
\]
Indeed each integral of $|f_n|^4$ is $O_J(1+\int_{1/2}^{1-\mu}(1-x^2)^{-1}\dd x)=O_J(\log T)$ by $\dd z/\dd x=z/x\ll_J1$ on $x\ge1/2$. Since
the blocks are disjoint, no additional factor $N/S$ arises when summing the integrated
squared coefficient norms. Integrating
the estimate of Lemma~\ref{lem:fixed} in $z$ and summing the weights in
\eqref{eq:rectangles}, we obtain for each $h$, after division by $1+Y^{-2}$,
\[
 \ll_*\frac{Y}{T^3G(1+Y^{-2})}
       \sum_K K\{TG+K^2(1+G\Delta_K)\}
 \ll_*\frac1G+\sum_K\frac{K^3\Delta_K}{N_0^3},
\]
using $G\le T$ and dyadic summation of the powers of $K$. We have
\[
 \sum_K\frac{K^3\Delta_K}{N_0^3}\ll_J
 \begin{cases}
 |h|/N_0,& |h|\le H_*,\\
 D_*/N_0^2+\sqrt{|h|D_*}/N_0^{3/2},& |h|>H_* .
 \end{cases}
\]
Indeed $|h|S\le D_*$ for longer shifts.
Summing over $h$ and multiplying by $M_Y$, we obtain, up to a factor $T^\epsilon$,
\begin{equation}\label{eq:fourcosts}
 \begin{aligned}
 &M_Y\left(\frac{\sqrt{D_*}}G+\frac{H_*^2}{N_0}
 +\frac{D_*^{3/2}}{N_0^2}+\frac{D_*^{5/4}}{N_0^{3/2}}\right)\\
 &\qquad\ll T^{-\eta+(\theta+\gamma)/2}+T^{-1/9}
       +T^{-1/2+3(\theta+\gamma)/2}+T^{-1/4+5(\theta+\gamma)/4}.
 \end{aligned}
\end{equation}
Here $\sum_{h\le\sqrt{D_*}}\sqrt h\ll D_*^{3/4}$. Since $Y/M_Y\le1$ and $\theta+\gamma<1/12+1/200$, the last two terms are $O(T^{-1/9})$, proving the bound for the spectrally averaged ranges.

\subsection{Integration by parts}\label{sec:ibp}
Put $t=t_j$, $z=y/Y$, $c=2\pi Yz/t$ and use the signed
coordinates of Section~\ref{sec:roots}. On the cutoff support
$x_1\le1-\mu$, $r^2\ge\mu$, we need
\[
 |\phi'|\gg_{J,L,\gamma}T^{\theta+\gamma/2},\qquad
 r^2|\phi'|\gg_{J,L,\gamma}T^{\gamma/2}.
\]
These control respectively derivatives of the test and of the
Bessel amplitudes and $1/\phi'$.

\emph{The phase $\phi_-$.}
Here $|h|>H_*$, $|ah|>D_*$, $|h|\le|a|$.
After subtracting $v$ from the four indices, the multiset is
$\{0,h,a,a+h\}$; the ordered distances from its maximum are
$0,|h|,|a|,|h|+|a|$. Hence $d=c|h|$, $e=c|a|$, and
\[
 td\gg_J T^{4/9}Y/M_Y,\qquad
 tde\gg_J T^{\theta+\gamma}(Y/M_Y)^2.
\]
As $Y/M_Y\gg_L1/\log T$ and $sR^2\le1$,
\eqref{eq:roots} gives the required bound for $|\phi'|$.
Using $s^2\le r^2+2d$ and $R^2\le r^2+2(d+e)$ in
\eqref{eq:roots}, we get
\[
 r^2|\phi'|\gg_J\frac{tr^2de}{(r+\sqrt d)(r^2+e)}
 \gg_J
 \begin{cases}
  tde/r,&e\le r^2,\\
  tdr,&d\le r^2<e,\\
  tr^2\sqrt d,&r^2<d.
 \end{cases}
\]
Use $r\le1$ in the first case, $r\ge\xi$ in the second,
and $\sqrt d>r$ in the third. The last two bounds follow
from $tdr\gg_{J,L}T^{1/9+\gamma/2}/\log T$ and
$tr^3\ge t\xi^3\ge T^{3\gamma/2}$, respectively. Both
dominate $T^{\gamma/2}$.

\emph{The phase $\phi_+$.} We have $|h|>H_*$.
The differences $q(c(u+h))-q(cu)$ and $q(c(v+h))-q(cv)$ have the same sign, since $q$ is decreasing on $(0,1)$.

The two arguments in the difference containing $x_1$ are separated by $d_h=c|h|$, which need
not be the smaller gap.
Consequently,
\[
 |\phi'|\gg_J t d_h
 \frac{2x_1-d_h}{q(x_1-d_h)+r},
 \qquad
 t d_h\gg_J T^{4/9}Y/M_Y.
\]

If $x_1\le1/2$, then $r\asymp1$ and
$|\phi'|\gg_J td_h\xi\gg_{J,L}T^{1/9+\gamma/2}/\log T$,
which suffices since $\theta\le1/12$.
If $x_1>1/2$, then $q(x_1-d_h)^2\le r^2+2d_h$, so
\[
 |\phi'|\gg_J\frac{td_h}{r+\sqrt{d_h}}\gg_J td_h,\qquad
 r^2|\phi'|\gg_J
 \begin{cases}
 td_h\xi,& d_h\le r^2,\\
 tr^3,& d_h>r^2.
 \end{cases}
\]
The bounds for $td_h\xi$ and $tr^3$ now follow as for $\phi_-$, since $td_h\gg_J T^{4/9}Y/M_Y$.

\emph{Other sign patterns.} It remains to treat tuples with at
least three equal Bessel signs, and tuples with two Bessel signs of
each kind but a relation in which the absolute value of one Fourier index equals the sum of
the absolute values of the other three.
In the first case, $|\phi'|\gg_J tr\ge t\xi$ up to constants, and $r^2|\phi'|\gg_J tr^3$. In the second case $n_1=n_2+n_3+n_4$. Here $d=x_3+|x_4|\ge2\xi$ and $e=x_1-x_3\ge x_1/2$, since $x_2\ge x_3$. By \eqref{eq:roots}, $|\phi'|\gg_J t\xi x_1$. For $x_1\le1/2$ this is $\gg_J t\xi^2$ with $r\asymp1$. For $x_1>1/2$ we have $|\phi'|\gg_J t\xi$ and $r^2|\phi'|\gg_J t\xi^3$. This exhausts the sign choices.

\emph{Repeated integration by parts.}
A power saving from $t\xi^3\asymp T^{3\gamma/2}$ requires $\gamma>0$.
The disk estimate in Lemma~\ref{lem:relative} gives
$O_{m,J}(q(x_i)^{-1/2}r^{-2m})$ for the $m$th derivative of
$q(x_i)^{-1/2}$. Put $F=\max(T^\theta,r^{-2})$ and, up to the
constant from the sine expansion,
\[
 A_0(z)=t^{-2}\psi_j(z)\prod_{i=1}^4
 \chi_{\xi,\mu}(|x_i|)q(x_i)^{-1/2}.
\]
Keep $Ys_j^2$ and the Hecke eigenvalues outside the integral.
The lower cutoff varies only for $\xi\le x=|x_i|\le2\xi$,
where $x'/\xi=x/(z\xi)\ll_J1$; the upper cutoff varies only
for $\mu\le1-x\le2\mu$, where $r^2\le1-x^2\le4\mu$
and $|x'|/\mu\ll_J r^{-2}$. Higher derivatives of $x$ vanish.
Thus $|A_0^{(i)}|\ll_{i,J}t^{-2}r^{-2}F^i$.
With $A_{l+1}=(A_l/\phi')'$, Leibniz's rule and
\eqref{eq:rel} give by induction (without differentiating $F$)
\[
 |A_l^{(i)}|\ll_{k,J}t^{-2}r^{-2}F^{l+i}|\phi'|^{-l},
 \qquad l+i\le k.
\]
The two phase bounds give
\[
 \frac{F}{|\phi'|}=\max\left\{\frac{T^\theta}{|\phi'|},
 \frac1{r^2|\phi'|}\right\}\ll_{J,L,\gamma}T^{-\gamma/2}.
\]
On the integration interval
$J\cap\bigcap_{i=1}^4\{z:\xi\le |x_i(z)|\le1-\mu\}$,
$\phi'$ does not vanish, and the product of test and cutoffs
and its derivatives through order $k-1$ vanish at the endpoints.
With $C^k$ regularity, $k$ integrations by parts give
$|\int A_0e^{i\phi}\dd z|\ll_{k,J,L,\gamma}
t^{-2}\mu^{-1}T^{-k\gamma/2}$.
All indices are at most $N$, and fixing one leaves at most
$N^2$ choices for the others with fixed Fourier signs. Hence
H\"older and \eqref{eq:grs} give
\[
 \sum_{\boldsymbol n}\prod_i|\lambda_j(n_i)|
 \le\prod_{i=1}^4\left(N^2\sum_{m\le N}|\lambda_j(m)|^4\right)^{1/4}
 \ll_*N^3.
\]
Multiplying by the factors outside the integral and using $k\gamma/2\ge4$, we obtain
\[
 YT^\epsilon N^3T^{-2}\mu^{-1}T^{-k\gamma/2}
 \ll_{J,L}T^{-7/3-\gamma+\epsilon}Y^{-2}.
\]
Since $\av1\ll_\epsilon T^\epsilon$ and $M_Y\le T^{1/3}$,
this suffices after averaging. Since the bound is uniform in the test functions, we obtain
\eqref{qt:scale}.\hfill$\square$

\section{Fourth moments on the modular surface and in the cusp}\label{sec:cusp}
\subsection{The fourth moment on the modular surface}\label{sec:assembly}
Write $D(f;y)=U(f;y)-3V(f;y)^2$.
For $f,g$ with finite $\|\cdot\|_{4,Y}$ norms and measurable
$W$ with $|W|\le1$ supported on $y\ge Y$,
\begin{equation}\label{eq:transfer}
 \left|\int W(y)\big(D(f;y)-D(g;y)\big)\dd\lambda\right|
 \ll \|f-g\|_{4,Y}(\|f\|_{4,Y}+\|g\|_{4,Y})^3 .
\end{equation}
Indeed, put $f_y=f(\cdot+iy)$ and $g_y=g(\cdot+iy)$.
For the horizontal norms with $p=2,4$, the reverse triangle
inequality gives
\[
 |\|f_y\|_p^4-\|g_y\|_p^4|
 \ll\|f_y-g_y\|_p(\|f_y\|_p+\|g_y\|_p)^3.
\]
Use $\|\cdot\|_2\le\|\cdot\|_4$ on $\R/\Z$ and H\"older
in $|W|\dd\lambda$.
Thus for $y_0/4\le Y\le t$, $\delta_t\le m\le b\le1/4$,
\eqref{eq:pair}, \eqref{eq:transfer} and
Proposition~\ref{bs:cut} give
\begin{equation}\tag{7.1a}\label{eq:transfer-common}
\begin{aligned}
 &\left|\int W(y)\bigl(D(u_j;y)-R(P_{b,m};y)\bigr)\dd\lambda\right|\\
 &\quad\ll_*\left(t^{-1}+\frac{m+b^2}{Y}
                  +\frac{\sqrt m+b}{Y^2}\right)^{1/4}
             \left(t^{-1}+Y^{-1}+Y^{-2}\right)^{3/4}
             +t^{-1}.
\end{aligned}
\end{equation}
Here \eqref{bs:cusp} and \eqref{bs:cutoff} bound the fourth
power of $\|u_j\|_{4,Y}+\|P_{b,m}\|_{4,Y}$ by
$O_*(t^{-1}+Y^{-1}+Y^{-2})$, after applying the triangle
inequality, and \eqref{bs:overlap} bounds the overlap.
For the sharp upper cutoff ($\delta_t\le m\le1/4$) omit the
$b$-terms.
\begin{proof}[Proof of Theorem~\ref{th:main}]
By \eqref{hv:bound}, we have the required bound for the variance term in \eqref{eq:split}.
It remains to estimate $D(u_j;y)$.
Let $\chi(z)=\chi_0(z)-\chi_0(2z)$, with $\chi_0$ smooth
nonincreasing, one below $5/4$ and zero above $7/4$.
Then $0\le\chi\le1$, $\supp\chi\subset[5/8,7/4]$ and
$\sum_{l\in\Z}\chi(y/2^l)=1$.
Retain $y_0/2\le Y=2^l\le T^{1/8}$. Since
$|D(u_j;y)|\le4U_j$, the omitted lower scales
($y<7y_0/8$) contribute $O_*(T^{-2\pi})$ by
\eqref{eq:bottom} with $B=8$ and \eqref{eq:globalL4};
the upper ones ($y>5T^{1/8}/8$) contribute $O_*(T^{-1/8})$
by $w\le1$ and \eqref{bs:cusp}.

Fix $\gamma=\min(1/400,\epsilon/4,\eta/4)$ and
$k=\lceil8/\gamma\rceil$ before letting $T$ grow.
Apply \eqref{eq:transfer-common} once to $P_j^*=P_{\xi,\mu}$
with the combined weight $W=w\sum_Y\chi(y/Y)$ on the retained scales.
This weight lies in $[0,1]$ and is supported on $y\ge y_0/4$.
At height $y_0/4$, $b=\xi$, $m=\mu$, the combined error from replacing $u_j$ by $P_j^*$ and
the overlap correction is $O_*(\xi^{1/4}+T^{-1})$,
where $\xi^{1/4}=T^{-1/12+\gamma/8}$.
Put $\psi_Y(z)=\chi(z)w(Yz)$. By the bounded logarithmic
derivatives of Section~2.3 and compact support of $\chi$,
$\psi_Y/C_k\in\mathcal D_0([1/2,2])$ with $C_k$ independent
of $Y$. The unpaired integral $\int W(y)R(P_j^*;y)\dd\lambda$
equals $\sum_Y R_{\psi_Y,Y}(P_j^*)$. Thus
\begin{equation}\label{eq:assemble}
 \begin{aligned}
 e_j\le{}& 3\int_0^\infty (V_j-c_X)^2\dd\omega
       +\sum_Y|R_{\psi_Y,Y}(P_j^*)|\\
 &+O_\delta\big(T^\delta(T^{-1/8}+\xi^{1/4}+T^{-1})\big).
 \end{aligned}
\end{equation}
Apply \eqref{hv:bound} and Proposition~\ref{prop:scale}
with $L=16$, $\theta=0$, since $Y\ge(16\log T)^{-1}$.
Using $\sum_Y(1+Y^{-2})/M_Y\ll(\log T)^2$ and $\av1\ll_*1$, we obtain
\begin{equation}\label{eq:costs}
 \begin{aligned}
 \av e_j\ll_*{}&\frac1{\sqrt T\,G}+T^{-2/3}+T^{-1/8}+T^{-1}\\
 &+T^{-1/12+\gamma/8}+T^{-\eta+\gamma/2}+T^{-1/9}.
 \end{aligned}
\end{equation}
With $\gamma,k$ fixed, take the total $\ll_*$ loss at most
$T^{\epsilon/2}$. Since $\gamma\le\epsilon/4$, the two error terms $T^{-1/12+\gamma/8}$ and $T^{-\eta+\gamma/2}$ are
$O(T^{-\tau_*+\epsilon/8})$ and all other terms save at least
$\tau_*$. This proves \eqref{eq:main}, also at $\eta=1/12$.
\end{proof}

\begin{corollary}\label{cor:density}
Under the hypotheses of Theorem~\ref{th:main}, for each fixed real
$r\ge1$ we have
\[
 \av e_j^r\ll_{r,\eta,\epsilon} T^{-\tau_*+\epsilon}.
\]
For $0<\delta<\tau_*$, the proportion of forms in the interval
for which $e_j>t_j^{-\delta}$ is $O_{\eta,\delta,\epsilon}(T^{-\tau_*+\delta+\epsilon})$
for every $\epsilon>0$.
In each parity and for fixed $0<\delta<1/12$, the number of forms with $2\le t_j\le R$ and $e_j>t_j^{-\delta}$ is
$O_{\delta,\epsilon}(R^{2-1/12+\delta+\epsilon})$.
\end{corollary}

\begin{proof}[Proof of Corollary~\ref{cor:density}]
By \eqref{eq:globalL4}, $e_j\ll_*1$, so \eqref{eq:main} bounds all the asserted moments. Markov's
inequality and \eqref{eq:counting} bound the exceptional proportion by $O((T+G)^\delta\av e_j)$. For the cumulative count sum over disjoint windows $T=(11/10)^n$, $G=T/10$, $\eta=1/10$, including the final one in full. This gives $O_{\delta,\epsilon}(R^{2-1/12+\delta+\epsilon})$.
\end{proof}

Section~7.2 removes the transition range before applying \eqref{eq:four-bv}. Section~7.3 smooths the lower endpoint to apply Proposition~\ref{prop:scale}. Both use $J_j$ from Section~5.4.
\subsection{Integration from a variable lower limit}
\begin{proof}[Proof of Theorem~\ref{th:cusp} and \eqref{eq:max}]

Fix $1\le Y\le T$ and
$\sigma=\max\{\delta_t,1/(16Y^2)\}\le1/4$ for large $T$.
Let $P$ be the sharp-cutoff polynomial of Proposition~\ref{bs:cut}
with $m=\sigma$.
Apply \eqref{eq:transfer-common} with $W=\mathbf1_{[Y,\infty)}$
and multiply by $Y$. Since $1\le Y\le T<t$, the combined error from replacing $u_j$ by $P$
and the overlap correction is
\[
 \ll_* (Y/t+\sigma+\sqrt\sigma/Y)^{1/4}+Y/t.
\]
Using $\delta_t=(Y^{-2})^{1/3}(Y/t)^{2/3}\le Y^{-2}+Y/t$ and
$2\sqrt\sigma/Y\le\sigma+Y^{-2}$, this is
$O_*((Y/t)^{1/4}+Y^{-1/2}+Y/t)$.

For $B=2^lY$ put $z=y/B$, $N=t/(2\pi B)$ on $[B,2B]$.
If $N<1$, $P$ vanishes. Otherwise use the ordering in
Lemma~\ref{lem:fbstrip}. All four factors oscillate on
$[1,2]\cap(0,(1-\sigma)N/n_1]$, since $\sigma\ge\delta_t$.
Apply \eqref{eq:four-bv} with constant $b$ and
\eqref{eq:stripholder} with $a_n=\lambda_j(n)$, using
\eqref{eq:grs}, $2N\le2t$ and \eqref{eq:weights}.
Neither bound requires $B\ge T^{1/2}$. Hence
\[
 \left|\int_B^{2B}R(P;y)\dd\lambda\right|
 \ll_*Bt^{-3}\sigma^{-1/4}N^3\sum_{1\le u,v\le2N}(uv)^{-1}
 \ll_*\sigma^{-1/4}B^{-2}.
\]
Summing over the intervals and multiplying by $Y$, we obtain an error of
$O_*(\sigma^{-1/4}/Y)=O_*(Y^{-1/2})$. Since
$Y\int_Y^\infty\dd\lambda=1$,
\[
 c_4F_j(Y)=Y\left|\int_Y^\infty
 (D(u_j;y)+3(V_j^2-c_X^2))\dd\lambda\right|.
\]
The preceding bounds and \eqref{eq:cusp-variance} give
$F_j(Y)\ll_\delta T^\delta d_T(Y)+p(Y)J_j$ for $1\le Y\le T$,
with constants and $J_j$ independent of $Y$.
As $p(Y)\ll d_T(Y)$,
\begin{equation}\label{eq:cuspindividual}
 \sup_{2\le Y\le T}F_j(Y)/d_T(Y)\ll_\delta T^\delta+J_j.
\end{equation}
Squaring and averaging, using \eqref{eq:cusp-variance} and $\av1\ll_*1$, we obtain \eqref{eq:max}.
Cauchy--Schwarz and $d_T(Y)\le L^{-1/2}+(U/T)^{1/4}$
on $[L,U]$ give \eqref{eq:hybrid}.

\end{proof}

\subsection{Smoothing a moving boundary}
\begin{proof}[Proof of Corollary~\ref{th:allcusp}]
\emph{Uniform tail bound.}
Assume $G\ge T^{1/2+\eta}$, and set
$\kappa=\min(2\eta/3,1/12)$, with $\gamma,k$ as in
Section~\ref{sec:assembly}. Put
\[
 \mathcal R_j=\sum_{\substack{B=2^l\\1/2\le B\le T^{1/3}}}
 B\sup_{\psi\in\mathcal D_\kappa([1/2,2])}|R_{\psi,B}(P_j^*)|.
\]
By Proposition~\ref{prop:scale} with $\theta=\kappa$, $L=2$,
using $B(1+B^{-2})/M_B\ll1$, $\kappa\le2\eta/3$ and
$\kappa<1/9$, we have $\av\mathcal R_j\ll_*T^{-\kappa+\gamma/2}$.

Fix a nonnegative smooth $\varphi$ of integral one supported
in $(0,1)$ and let $s=T^{-\kappa}$, with
$M_j^\pm(Y)=\int_0^1\varphi(v)M_j(Ye^{\pm sv})\dd v$.
For $2\le Y\le T^{1/5}$, monotonicity gives
\[
 YM_j^+(Y)\le YM_j(Y)\le YM_j^-(Y),\quad
 Y\int_0^1\frac{\varphi(v)c_4}{Ye^{\pm sv}}\dd v=c_4+O(s).
\]
Extend $\varphi$ by zero. By Tonelli's theorem, the weights in the integrals against
$U_j\dd\lambda$ are
\[
 W_Y^+(y)=\int_{-\infty}^{\log(y/Y)/s}\varphi(v)\dd v,\quad
 W_Y^-(y)=\int_{-\log(y/Y)/s}^{\infty}\varphi(v)\dd v.
\]
They lie in $[0,1]$, vanish below $Y/2$ for large $T$, and
$(y\partial_y)^iW_Y^\pm\ll_i s^{-i}$.
By the main-term identity above,
\[
 YM_j^\pm(Y)-c_4
 =Y\int_0^\infty W_Y^\pm(y)(U_j(y)-c_4)\dd\lambda+O(s).
\]
By \eqref{eq:cusp-variance}, the contribution of the second term in
$U_j-c_4=D(u_j;y)+3(V_j^2-c_X^2)$ is bounded by
\[
 3Y\int_{Y/2}^\infty|V_j^2-c_X^2|\dd\lambda
 \le6p(Y/2)J_j\ll T^{-1/4}J_j.
\]
For $D(u_j;y)$ use the partition of unity of
Section~\ref{sec:assembly}. As $|D(u_j;y)|\le4U_j$,
the contribution of scales $B>T^{1/3}$ is $O_*(YT^{-1/3})$ by \eqref{bs:cusp}.
On retained scales
$W=W_Y^\pm\sum_{B\le T^{1/3}}\chi(y/B)$ lies in $[0,1]$
and is supported on $y\ge Y/2$. By
\eqref{eq:transfer-common} at height $Y/2$, $b=\xi$, $m=\mu$,
the combined error from replacing $u_j$ by $P_j^*$ and the overlap correction, after
multiplication by $Y$, is
$O_*((Y/T)^{1/4}+\mu^{1/8}+Y/T)$ (using $Y\ge2$ and
$\xi=\sqrt\mu$).
If $\chi(y/B)W_Y^\pm(y)\ne0$, then $Y/2\le y<2B$,
so $B>Y/4\ge1/2$. The derivative bounds give
$\chi(z)W_Y^\pm(Bz)/C_k\in\mathcal D_\kappa([1/2,2])$.
Since $Y/B<4$, the contribution of the unpaired terms, after multiplication by $Y$, is
$O_k(\mathcal R_j)$. As $YT^{-1/3}\le T^{-2/15}$ and
$(Y/T)^{1/4}\le T^{-1/5}$, combining the two smoothed bounds
with $YM_j^+(Y)\le YM_j(Y)\le YM_j^-(Y)$ gives
\[
 \sup_{2\le Y\le T^{1/5}}F_j(Y)
 \ll_{k,\delta}\mathcal R_j+T^{-1/4}J_j+
 T^\delta(T^{-\kappa}+T^{-2/15}+T^{-1/12+\gamma/8}).
\]

For $Y\ge T^{1/5}$, $Y^{-1/2}\le T^{-1/10}\le T^{-\kappa}$;
use \eqref{eq:cuspindividual}. Combining the estimates in the two ranges, we obtain
\[
 \sup_{2\le Y\le T}\frac{F_j(Y)}{T^{-\kappa}+(Y/T)^{1/4}}
 \ll_{k,\delta}T^\kappa\mathcal R_j+J_j+T^{\delta+\gamma/8}.
\]
By $\av1\ll_*1$, \eqref{eq:cusp-variance} and the bound
for $\av\mathcal R_j$, the mean is
$\ll_* T^{\gamma/2}+1+T^{\delta+\gamma/8}$.
Take $\delta=\epsilon/4$ and total $\ll_*$ loss $T^{\epsilon/2}$.
Since $\gamma\le\epsilon/4$, this gives
\[
 \av\sup_{2\le Y\le T}\frac{F_j(Y)}{T^{-\kappa}+(Y/T)^{1/4}}
 \ll_{\eta,\epsilon} T^\epsilon .
\]
Monotonicity of the denominator gives the assertion up to $U$.
For $T<Y\le t_j$ the quotient is $\ll_*1$ by
\eqref{bs:cusp} at $T$, since $t_j\asymp T$ and the
denominator is bounded below.

\emph{Construction of the common density-one set.} For the simultaneous assertions take $\eta=1/8$, so $\tau_*=\kappa=1/12$. To obtain the sign-change estimate in Section~8.1 on the same set, include the variance integral in the following quantity.
\[
\begin{aligned}
 \mathcal E_j={}&1\\
 &+t_j\sup_{t_j^{1/2}\le Y<Z\le\infty}
 |\sqrt{I_j(Y,Z)}-\sqrt{c_4m(Y,Z)}|^2\\
 &+t_j\int_{t_j^{1/2}}^\infty |V_j-c_X|^2\dd\lambda\\
 &+t_j^{1/12}e_j\\
 &+\sup_{2\le Y\le t_j}
 \frac{F_j(Y)}{t_j^{-1/12}+(Y/t_j)^{1/4}}.
\end{aligned}
\]
For $G=T/10$, $T<t_j\le11T/10$ and $T^{1/2}\le t_j^{1/2}$, so the denominators with $t_j$ and $T$ are comparable uniformly in $Y$. By \eqref{eq:stripmax}, \eqref{eq:stripvar}, Theorem~\ref{th:main} and the preceding maximal estimate,
\[
 \av\mathcal E_j\ll_*1.
\]
Summing over consecutive windows of ratio $11/10$, we obtain $\sum_{2\le t_j\le R}\mathcal E_j
\ll_\epsilon R^{2+\epsilon}$.
Hence Markov's inequality on dyadic intervals,
with $\epsilon=1/(2r)$, gives
\[
 \#\{j:2\le t_j\le R,\ \mathcal E_j>t_j^{1/r}\}
 \ll_r R^{2-1/(2r)}
\]
for each integer $r\ge1$.

Choose $R_r\nearrow\infty$ strictly increasing, $R_1\ge2$, so the last count is at most $R^2/r$ for $R\ge R_r$. On $[R_r,R_{r+1})$ retain exactly the indices with $\mathcal E_j\le t_j^{1/r}$; let $\mathcal S$ be their union. For $R_r\le R<R_{r+1}$ every excluded index between $R_1$ and $R$ satisfies $\mathcal E_j>t_j^{1/r}$, so there are at most $O(1)+R^2/r=o(R^2)$ exceptions. By \eqref{eq:counting}, $\mathcal S$ has natural density one and $\mathcal E_j\le t_j^{o(1)}$ there.

For $j\in\mathcal S$ and an admissible strip with $m\ge t_j^{-1+\rho}$ the relative square-root error is at most $(\mathcal E_j/(c_4t_jm))^{1/2}\le t_j^{-\rho/2+o(1)}$. As in the proof of Corollary~\ref{cor:strip}, this yields the first line of \eqref{eq:common}; restricting the last supremum to $2\le Y\le t_j^h$ gives the second. The
set $\mathcal S$ is independent of both $\rho$ and $h$.

\end{proof}

\subsection{Exponential decay for \texorpdfstring{$Y=at$}{Y = at}}
For fixed $a>1/(2\pi)$ and $y\ge at$, \eqref{eq:far-tail} with $\alpha=2\pi a$, \eqref{eq:fourier}, \eqref{eq:weights} and $|\lambda_j(n)|\le2n$ give $|u_j(x+iy)|\ll_{a,\epsilon}t^\epsilon\sqrt y\,e^{-c_a y}$ by geometric summation. Integrating
the fourth power of this bound, we obtain $atM_j(at)\ll_a e^{-c'_a t}$. For
$a=1$, we obtain $F_j(t_j)\to1$ along the entire spectrum.

\section{Two geometric consequences}\label{sec:balls}
\subsection{Sign changes on horocycles}
\begin{proof}[Proof of Corollary~\ref{cor:sign}]
The real-analytic restriction either vanishes identically or has finitely many zeros. For each $k\ge1$, $K_j(y)\ge2k$ is equivalent to alternating strict signs at $2k$ cyclically ordered rational points on $\R/\Z$ (both conditions fail in the identically zero case). Countability of the tuples and continuity in $y$ show measurability.

For $j\in\mathcal S$, put $t=t_j$, $J=[Y,Z)$, $m=m(Y,Z)$ and
$E=\{y\in J:K_j(y)<t^{1-\delta}/y\}$.
Since $Y\ge t^{1/2}$, Chebyshev's inequality and the definition of
$\mathcal E_j$ in the proof of Corollary~\ref{th:allcusp} give
\[
 \lambda(\{y\in J:V_j(y)\notin[c_X/2,2c_X]\})
 \ll \mathcal E_j/t.
\]

Take $y\in J$ with $c_X/2\le V_j(y)\le2c_X$. Put $f(x)=u_j(x+iy)$ and $g=\operatorname{sgn} f$, and write $K=K_j(y)$, $N=t/(2\pi y)$. Horizontal norms are on $\R/\Z$, with $\widehat f(n)=\int_0^1f(x)e(-nx)\dd x$ and likewise for $g$. Since $V_j(y)>0$ and $\widehat f(0)=0$, $2\le K<\infty$. For dyadic $M\ge1$, put $E_M=\{n:M\le|n|<2M\}$ and $h=1/(4M)$. The set where $g(x+h)\ne g(x)$ has measure at most $Kh$ up to a null set. As $|e(nh)-1|^2\ge2$ on $E_M$, Parseval gives
\[
 2\sum_{n\in E_M}|\widehat g(n)|^2
 \le\|g(\cdot+h)-g\|_2^2\le4Kh=K/M.
\]
For $M\le N/4$, the scaled arguments satisfy $|n|/N<1/2$, so \eqref{eq:fourier}, \eqref{eq:weights}, Lemma~\ref{bs:kernel} and \eqref{eq:grs} give $\sum_{E_M}|\widehat f(n)|^2\ll_*M/N$. For other bands use $\|f\|_2^2\le2c_X$. Parseval and bandwise Cauchy--Schwarz give
\[
 \|f\|_1=\langle f,g\rangle
 \ll_* \sum_{M\le N/4}\sqrt{\frac MN}\sqrt{\frac KM}
        +\sum_{M>N/4}\sqrt{\frac KM}\ll_*\sqrt{\frac KN}.
\]
The first sum has $O(\log(2+N))$ equal summands (and is empty for $N<4$); the second is a
geometric series. On $E$ also $K<2\pi Nt^{-\delta}$.
Using $\|f\|_2\le\|f\|_1^{1/3}\|f\|_4^{2/3}$ and the preceding bound for $\|f\|_1$, we obtain
\[
 1\ll V_j(y)^3
 \le\|f\|_1^2 U_j(y)
 \ll_*t^{-\delta}U_j(y).
\] Integrating over $E\cap\{c_X/2\le V_j\le2c_X\}$ and adding the earlier Chebyshev bound gives
\[
 \frac{\lambda(E)}m\ll_\epsilon
 \frac{\mathcal E_j}{tm}+t^{-\delta+\epsilon}\frac{I_j(Y,Z)}m .
\]
On $\mathcal S$, $\mathcal E_j\le t^{o(1)}$ and \eqref{eq:common} gives $I_j(Y,Z)/m\ll1$. Since $tm\ge t^\rho$, the result follows.
\end{proof}

For the bound following Corollary~\ref{cor:sign}, fix $0<\sigma<\rho$ and use $\delta=\sigma/2$. The heights $y>t_j^{1-\rho+\sigma/2}$ have relative measure at most $t_j^{-1+\rho-\sigma/2}/m\le t_j^{-\sigma/2}$, also for $Z=\infty$. At the other nonexceptional heights $K_j(y)\ge t_j^{1-\sigma/2}/y\ge t_j^{\rho-\sigma}$.

\subsection{Variance of ball averages below the wavelength scale}
For a locally integrable function $f$ on $X$, also write $f$
for its $\Gamma$-invariant lift to $\mathbb H$.
For a lift $\widetilde w$ of $w\in X$, let
$B_{\mathbb H}(\widetilde w,R)$ denote the hyperbolic ball
of radius $R>0$ centered at $\widetilde w$. Put
\[
 \begin{gathered}
 A_Rf(w)=\frac{\int_{B_{\mathbb H}(\widetilde w,R)}f(z)\dd A(z)}
 {4\pi\sinh^2(R/2)},\\
 \mathcal V_j(R)=\|A_R(|u_j|^2)-1/v_X\|_{L^2(X,\dd A)}^2 .
 \end{gathered}
\]
The average is independent of the lift and counts multiplicity
under projection.

\begin{corollary}\label{cor:balls}
Under the hypotheses of Theorem~\ref{th:main}, uniformly for $0<b\le1$,
\begin{equation}\label{eq:ball}
 \av \sup_{0<R\le b/t_j}|\mathcal V_j(R)-6/\pi|
 \ll_{\eta,\epsilon} T^{-\tau_*+\epsilon}+b^2 .
\end{equation}
On the set $\mathcal S$ of Corollary~\ref{th:allcusp}, $\mathcal V_j(R_j)\to6/\pi$ for every choice of positive radii with $t_jR_j\to0$.
\end{corollary}
\begin{proof}
The Liouville measure on $T^1X$ with normalized direction
measure $\dd A\,\dd\alpha/(2\pi)$ is invariant under geodesic
flow. In polar coordinates $A_R$ averages over directions
and radii $0<s<R$ with density $\sinh s/(\cosh R-1)$.
By invariance of the Liouville measure and Jensen's inequality, $A_R$ preserves integrals
and is an $L^2$ contraction (directions through elliptic points form a null
set). For smooth real $f$ with $f,|\nabla f|\in L^2(X)$,
with all norms and inner products here taken on $X$,
\[
 0\le\|f\|_2^2-\|A_Rf\|_2^2
 \le2\langle f-A_Rf,f\rangle\le R^2\|\nabla f\|_2^2.
\]
Indeed, $2\langle f-A_Rf,f\rangle$ is the directional and radial
average, integrated over $X$, of
$|f(\gamma_v(s))-f(\gamma_v(0))|^2$, where $\gamma_v$ is the
unit-speed geodesic with initial vector $v$.
Cauchy--Schwarz bounds it pointwise by
$s\int_0^s|\nabla f(\gamma_v(u))|^2\dd u$.
At fixed $s$, integration over $T^1X$ and flow invariance bound
the integral by $s^2\|\nabla f\|_2^2$.
The last inequality follows by averaging over $0<s<R$.

For $f=u_j^2-c_X$, we have $A_R1=1$ and $\|u_j\|_2=1$, so
$\mathcal V_j(R)=\|A_Rf\|_2^2$ and
$\|f\|_2^2=\int_Xu_j^4\dd A-c_X$, with
$|\|f\|_2^2-2c_X|=e_j$.
Testing the eigenvalue equation against $u_j^3$ and integrating by parts (justified by
cuspidal decay), we obtain
\[
 \|\nabla f\|_2^2=\tfrac43(1/4+t_j^2)\int_Xu_j^4\dd A.
\]
Thus $|\mathcal V_j(R)-6/\pi|$ is at most
$e_j+\tfrac43R^2(1/4+t_j^2)(3c_X+e_j)$. In particular,
\[
 |\mathcal V_j(R)-6/\pi|\ll e_j+(t_jR)^2
 \qquad(0<R\le t_j^{-1}).
\]
For $0<R\le b/t_j$, $0<b\le1$, the error is
$O(e_j+b^2)$. Theorem~\ref{th:main} and \eqref{eq:counting}
give \eqref{eq:ball}. On $\mathcal S$, $e_j\to0$ by its
construction; the individual bound gives the asserted limit.
\end{proof}

\section*{Declaration of AI Use}
In addition to the research uses described under AI methodology in
Section~\ref{sec:proof-outline}, OpenAI's ChatGPT was used for drafting,
editing, and translating the manuscript. Each author independently
verified all mathematical statements, proofs, computations, and references,
reviewed the AI-assisted material, and takes full responsibility for the
originality, accuracy, and integrity of the manuscript.

\section*{Acknowledgments}
The first author was supported by the National Research Foundation of
Korea (NRF) grant funded by the Korea government (MSIT)
(No.~RS-2026-25601245).

\section*{Other declarations}
\noindent\textbf{Competing interests.} The authors declare no competing interests.

\smallskip
\noindent\textbf{Data availability.} No datasets or computational code are
required for the proofs in this paper.

\smallskip
\noindent\textbf{Author contributions.} Both authors contributed to the
research and the preparation of the manuscript. Both authors read and
approved the final manuscript.

\end{document}